\PassOptionsToPackage{hyperfootnotes=false}{hyperref}
\documentclass[a4paper,fleqn]{cas-sc}
\usepackage[numbers]{natbib}
\let\qed\relax 
\usepackage{amsthm}
\IfFileExists{stix.sty}{}{\usepackage{lmodern}}
\usepackage{enumitem,needspace,microtype}

\ExplSyntaxOn
\cs_set:Npn \__first_footerline: { \mbox{} }
\ExplSyntaxOff

\hypersetup{
  pdftitle={C2-cofiniteness of vertex operator algebras and their twisted modules},
  pdfkeywords={vertex operator algebra, twisted module, contragredient module,
               C2-cofiniteness, regularity, graded dimension, quantum dimension}
}

\ifdefined\pdfglyphtounicode
  \pdfglyphtounicode{parenleftbig}{0028}
  \pdfglyphtounicode{parenrightbig}{0029}
  \pdfglyphtounicode{parenleftBig}{0028}
  \pdfglyphtounicode{parenrightBig}{0029}
  \pdfglyphtounicode{parenleftbigg}{0028}
  \pdfglyphtounicode{parenrightbigg}{0029}
  \pdfglyphtounicode{parenleftBigg}{0028}
  \pdfglyphtounicode{parenrightBigg}{0029}
  \pdfglyphtounicode{slashbigg}{002F}
  \pdfglyphtounicode{circleplustext}{2A01}
  \pdfglyphtounicode{circleplusdisplay}{2A01}
  \pdfglyphtounicode{summationtext}{2211}
  \pdfglyphtounicode{summationdisplay}{2211}
  \pdfglyphtounicode{producttext}{220F}
  \pdfglyphtounicode{productdisplay}{220F}
  \pdfglyphtounicode{uniontext}{22C3}
  \pdfglyphtounicode{intersectiontext}{22C2}
  \pdfglyphtounicode{intersectiondisplay}{22C2}
\fi

\newtheorem{theorem}{Theorem}[section]
\newtheorem{conjecture}[theorem]{Conjecture}
\newtheorem{proposition}[theorem]{Proposition}
\newtheorem{lemma}[theorem]{Lemma}
\newtheorem{corollary}[theorem]{Corollary}
\theoremstyle{definition}
\newtheorem{remark}[theorem]{Remark}
\newcommand{\remarkendsymbol}{\ensuremath{\lozenge}}
\newcommand{\remarkend}{\begingroup\let\qedsymbol\remarkendsymbol\qed\endgroup}
\theoremstyle{plain}
\numberwithin{equation}{section}

\newcommand{\C}{\mathbb C}
\newcommand{\Q}{\mathbb Q}
\newcommand{\Z}{\mathbb Z}
\newcommand{\wt}{\operatorname{wt}}
\newcommand{\Span}{\operatorname{span}}
\newcommand{\cF}{\mathcal F}
\newcommand{\vac}{\mathbf1}
\newcommand{\floor}[1]{\lfloor #1\rfloor}
\newcommand{\Hom}{\operatorname{Hom}}
\newcommand{\op}{\mathcal X}
\newcommand{\dif}{\mathsf D}

\begin{document}
\raggedbottom
\clubpenalty=8000
\widowpenalty=8000
\displaywidowpenalty=8000

\shorttitle{$C_2$-cofiniteness of vertex operator algebras and their twisted modules}
\shortauthors{Yang Shen}
\title[mode=title]{\texorpdfstring{$C_2$}{C2}-cofiniteness of vertex operator algebras and their twisted modules}
\author[1]{Yang Shen}
\cormark[1]
\ead{2411837@tongji.edu.cn}
\affiliation[1]{organization={School of Mathematical Sciences, Tongji University},
  addressline={1239 Siping Road}, city={Shanghai}, postcode={200092}, country={China}}
\cortext[1]{Corresponding author}
\let\printorcid\relax

\begin{abstract}
Let $g$ be a finite-order automorphism of a vertex operator
algebra $V$. We prove that for simple $V$, one $C_2$-cofinite
irreducible ordinary $g$-twisted module forces $V$ to be
$C_2$-cofinite. For every finite-order automorphism $h$ of $V$,
each irreducible weak $h$-twisted module is then ordinary and
$C_2$-cofinite.

For arbitrary $V$, an irreducible ordinary $g$-twisted module $M$
is $C_2$-cofinite if and only if its contragredient $M'$ is.
Both are then $C_j$-cofinite for every $j\ge1$, even when the
sums over modes $x_n$ with $n<1-j$ are restricted to a single
finite set of positive-weight states, independent of $j$ and
common to $M$ and $M'$.

For an irreducible weak $g$-twisted module $R$, set
$A=V/\operatorname{Ann}_V R$. We prove that $R$ is ordinary and
$C_2$-cofinite precisely when the contragredient $A'$ is
$C_2$-cofinite. Equivalently, $A$ has a least nonzero ideal $S$
and the vertex subalgebra $\C\vac+S$ is $C_2$-cofinite. We
construct such modules with $\dim(A/C_2(A))=\infty$.

If $V$ is $g$-regular, every finitely generated weak $g^{-1}$-twisted
module is $C_j$-cofinite for all $j\ge1$. We show that $g$-rationality
and $C_2$-cofiniteness imply regularity for both twists. Conversely,
for simple $V$ admitting a nonzero weak $g$-twisted module,
$g$-regularity implies $g$-rationality and $C_2$-cofiniteness.

For $R$ ordinary and $C_2$-cofinite, we use permutation twists to
prove that the graded dimensions of $R$ and $A$ at $e^{-t}$ both
have logarithm $a/t+O(1)$ as $t\downarrow0$ with the same
$a\ge0$. For simple $C_2$-cofinite $V$ of CFT type, we prove that
irreducible weak $g$-twisted modules have finite, strictly
positive quantum dimensions without assuming rationality of
$V^g$.
\end{abstract}

\ExplSyntaxOn
\box_if_exist:NT \g_stm_key_box { \box_gset_wd:Nn \g_stm_key_box { 0pt } }
\ExplSyntaxOff
\maketitle
\hypersetup{pdfauthor={Yang Shen},pdfsubject={Vertex operator algebras}}

\section{Introduction}

Let $V$ be a vertex operator algebra over $\C$ and put
$C_2(V)=\Span\{x_{-2}y\mid x,y\in V\}$. Recall that $V$ is
$C_2$-cofinite if $C_2(V)$ has finite codimension in $V$.
Zhu introduced this condition in his work
on the modular invariance of characters \cite{Zhu}. Can one
detect $C_2$-cofiniteness of $V$ from a single irreducible
ordinary module? We prove that for simple $V$ one such
$C_2$-cofinite module suffices, even if the module is twisted
by an automorphism of finite order (Corollary~\ref{cor:simple}).

For a weak $V$-module $W$, we use Li's subspaces \cite[(3.1)]{LiReg}
$C_j(W)=\Span\{x_{-j}w\mid x\in V,\ w\in W\}$ for $j\ge2$.
Suppose first that $V$ is $C_2$-cofinite and of CFT type.
Choose homogeneous representatives of a basis of $V/C_2(V)$. Buhl
\cite[Theorem~1]{Buhl} constructed a spanning set for a cyclic
weak module by applying modes of these representatives to a
generator. Using the restrictions on the mode indices in this
spanning set, Abe, Buhl and Dong
\cite[Proposition~5.2]{ABD} proved that every irreducible weak
$V$-module is $C_2$-cofinite. For twists of finite order, Yamauchi
\cite[Corollary~3.8]{Yam} proved that every irreducible weak
twisted module is ordinary. Tan \cite[Theorem~2.14]{Tan}
proved that every finitely generated weak twisted module is
$C_j$-cofinite for all $j\ge1$, allowing automorphisms of
arbitrary order.

For the converse, suppose that an ordinary untwisted module
$M$ is $C_2$-cofinite. A finite set of representatives for a
basis of $M/C_2(M)$ gives no \emph{a priori} bound on the weights
of the states $x\in V$ needed to span $C_2(M)$ by products
$x_{-2}u$. To recover information about $V$, one can pair
$M$ with its contragredient $M'$. In his work on fusion
products, Miyamoto \cite[Corollary~2]{MiF} proved that a simple
self-contragredient $V$ is $C_2$-cofinite if some nonzero
module $M$ and its contragredient $M'$ are both $C_2$-cofinite
in his sense. His result allows reducible modules. For
irreducible ordinary $M$ we prove that $C_2$-cofiniteness of
$M$ forces that of $M'$ and, for simple $V$, that of $V$ itself.
Both assertions hold for finite-order twists without assuming
$V\cong V'$.

\subsection*{Contragredient modules}
Let $g$ be an automorphism of $V$ of finite order $\ell$.
We allow negative weights in $V$ and assume neither simplicity
nor finite generation. We use the definitions of weak and ordinary
twisted modules in \cite[Definitions~3.1 and~3.2]{DLM}.

Our convention for the mode
indices on a weak $g$-twisted module $W$ is
\[
 \begin{aligned}
 V^\alpha&=\{x\in V:gx=e^{2\pi i\alpha}x\},
      &&\alpha\in[0,1)\cap\ell^{-1}\Z,\\
 Y_W(x,z)&=\sum_{n\in\alpha+\Z}x_n z^{-n-1},
      &&x\in V^\alpha.
 \end{aligned}
\]
Thus the indices for the same $x$ on a $g^{-1}$-twisted module
lie in $-\alpha+\Z$. We write $V^g=V^0$ for the fixed-point
subalgebra.

Following \cite[Definition~5.1]{CS} and \cite[Definition~2.1]{Tan},
we set, for each integer $j\ge2$,
\begin{equation}\label{eq:defCn}
 C_j^g(W)=\sum_{\alpha}\sum_{x\in V^\alpha}x_{\alpha-j}W
         =\sum_{x,\,n<1-j}x_n W .
\end{equation}
In sums over modes, $x$ ranges over homogeneous $g$-eigenvectors
and $n$ over the indices allowed by the twist. The second
equality follows by iterating
$(L(-1)x)_{n+1}=-(n+1)x_n$. For $j=1$ we also require $\wt x>0$
in both sums \cite[Definition~2.1]{Tan}. We call $W$
\emph{$C_j$-cofinite} if $\dim(W/C_j^g(W))<\infty$.
For $g=1$ we omit the superscript.

For an irreducible ordinary $g$-twisted module $M$, write
$M_{(\lambda)}$ for the $\lambda$-eigenspace of $L(0)$.
The restricted dual $M'=\bigoplus_{\lambda\in\C} M_{(\lambda)}^*$
carries a natural $g^{-1}$-twisted module structure
\cite[Lemma~3.7]{DLM}.

\Needspace{9\baselineskip}
\begin{theorem}\label{th:main}
Let $V$ be a vertex operator algebra and $g$ an automorphism of
finite order. Let $M$ be an irreducible ordinary $g$-twisted
$V$-module and $M'$ its contragredient $g^{-1}$-twisted module.~Then
\[
  \dim\bigl(M/C_2^g(M)\bigr)<\infty
   \quad\Longleftrightarrow\quad
  \dim\bigl(M'/C_2^{g^{-1}}(M')\bigr)<\infty .
\]
If either condition holds, both $M$ and $M'$ are $C_j$-cofinite
for every integer $j\ge1$.
\end{theorem}

Li \cite[Theorem~3.5 and Proposition~4.5]{Li} used a decreasing
filtration to prove $C_j$-cofiniteness for all $j\ge2$ when
both the vertex algebra and its untwisted module are
$C_2$-cofinite. Cao and Sun \cite[Proposition~6.4]{CS} obtained
the corresponding result for twists of finite order. For
irreducible ordinary modules, Theorem~\ref{th:main} dispenses
with the assumption that $V$ is $C_2$-cofinite and extends the
range from $j\ge2$ to $j\ge1$. More precisely, Corollary~\ref{cor:finiteset}
shows that if $M$ is $C_2$-cofinite, there is a single finite set
$X$ of homogeneous $g$-eigenvectors of positive weight in $V$ such that
\[
      \dim\bigg(W\bigg/\sum_{x\in X,\,n<1-j}x_n W\bigg)<\infty
                      \qquad(W=M,M',\quad j\ge1).
\]

For $j\ge2$, \eqref{eq:defCn} uses states of all weights. In the untwisted case Miyamoto
\cite[Definition~1]{MiF} requires $\wt x>1-j$. Huang
\cite[Definition~3.1]{Huang} requires $\wt x>0$. The three
subspaces can differ even for $j=2$ (Remark~\ref{rem:strict}\ref{rem:strictincl}),
but their cofiniteness conditions are equivalent on every weak
$g$-twisted module.
For a finite-dimensional quotient, the restriction to positive
weights increases its dimension by at most a factor depending
only on $V,g,j$ (Proposition~\ref{prop:positive}).

\subsection*{The quotient by the annihilator}
For an irreducible weak $g$-twisted module $R$, write
$\operatorname{Ann}_V R=\{a\in V:Y_R(a,z)=0\}$ and set
$A=V/\operatorname{Ann}_V R$.
Passing to $A$ leaves the $C_j$-spaces of $R$ unchanged.
If $R$ is ordinary, faithfulness over $A$ implies that the
coefficients of $\langle f,Y_R(a,z)u\rangle$, $f\in R'$, $u\in R$,
separate points of each weight space $A_d$. As linear forms in
$a$ they therefore span $A_d^*$, since $A_d$ is finite dimensional.
This leads us to the contragredient $A'=\bigoplus_d A_d^*$.

\Needspace{16\baselineskip}
\begin{theorem}\label{th:ideal}
Let $V$ be a vertex operator algebra and $g$ an automorphism of
finite order. Let $R$ be an irreducible weak $g$-twisted
$V$-module and put $A=V/\operatorname{Ann}_V R$. The following
conditions are equivalent.
\begin{enumerate}[label=\textup{(\alph*)},leftmargin=2.3em]
\item $R$ is ordinary and $C_2$-cofinite.
\item The contragredient $A'$ of the adjoint $A$-module is
$C_2$-cofinite.
\item There is a nonzero ideal $I$ of $A$ such that the vertex
subalgebra $\C\vac+I$ is $C_2$-cofinite.
\end{enumerate}
In this case $A$ has a unique minimal nonzero ideal $S$, contained
in every nonzero ideal. One may take $I=S$ in \textup{(c)}, and
$S$, $S'$ and $A'$ are $C_j$-cofinite as $A$-modules for every $j\ge1$.
\end{theorem}

If $V$ is $C_2$-cofinite, so is $A$. Taking $I=A$ in
Theorem~\ref{th:ideal}\textup{(c)} shows that $R$ is ordinary
and $C_2$-cofinite without any assumption of CFT type.

\Needspace{13\baselineskip}
\begin{corollary}\label{cor:simple}
Let $V$ be a simple vertex operator algebra. The following
conditions are equivalent.
\begin{enumerate}[label=\textup{(\alph*)},leftmargin=2.3em]
\item $V$ is $C_2$-cofinite.
\item For some finite-order automorphism $g$ of $V$, there exists
a $C_2$-cofinite irreducible ordinary $g$-twisted $V$-module.
\item For every finite-order automorphism $h$ of $V$, every
irreducible weak $h$-twisted $V$-module is ordinary and
$C_2$-cofinite.
\end{enumerate}
\end{corollary}
\begin{proof}
Since $V$ is simple, every irreducible weak twisted $V$-module
has zero annihilator. Thus $A=V$ and $I=V$ is the only choice
in Theorem~\ref{th:ideal}\textup{(c)}. This gives
$\textup{(b)}\Rightarrow\textup{(a)}\Rightarrow\textup{(c)}$.
Taking $h=1$ and the adjoint module $V$ gives
$\textup{(c)}\Rightarrow\textup{(b)}$.
\end{proof}

\Needspace{16\baselineskip}
\begin{remark}\label{rem:zhu}
The conjecture that every rational vertex operator algebra is
$C_2$-cofinite, which is part of Zhu's conjecture
\cite[Section~4.4, pp.~280--281]{Zhu}, is equivalent to the
following assertion: \emph{For every simple rational vertex
operator algebra $V$, there exist a finite-order automorphism $g$
of $V$ and a $C_2$-cofinite irreducible ordinary $g$-twisted
$V$-module.}

If the conjecture holds, take $g=1$ and the adjoint module $V$.
Conversely, assume the assertion and let $V$ be rational.
After a shift of its weight grading, the adjoint module is
admissible and hence a direct sum of irreducible $V$-modules.
These summands are ideals by skew-symmetry, and only finitely
many occur since $\vac$ generates $V$. Writing
$V=\bigoplus_{i=1}^r I_i$, we obtain an isomorphism of vertex
operator algebras via the quotient maps
\[
 V\cong\bigoplus_{i=1}^r V^{(i)},\qquad
 V^{(i)}=V\Big/\bigoplus_{j\ne i}I_j .
\]
Each $V^{(i)}$ is simple since it is isomorphic to $I_i$ as a
$V$-module. It is rational since every admissible $V^{(i)}$-module
is admissible over $V$ with the same submodules.
By Corollary~\ref{cor:simple}, each $V^{(i)}$ is $C_2$-cofinite.
Since the modes act componentwise,
\[
 V/C_2(V)\cong\bigoplus_{i=1}^r V^{(i)}/C_2(V^{(i)}),
\]
so $V$ is $C_2$-cofinite.\remarkend
\end{remark}

\Needspace{14\baselineskip}
\begin{remark}\label{rem:annihilator}
Let $V$ be an arbitrary vertex operator algebra.
\begin{enumerate}[label=\textup{(\alph*)},leftmargin=2.3em,
                  listparindent=\parindent,parsep=0pt]
\item\label{rem:sameann} \emph{Dependence on the annihilator.}
Let $g$ and $h$ be finite-order automorphisms of $V$, and let
$R_1$ and $R_2$ be irreducible weak $g$-twisted and $h$-twisted
$V$-modules, respectively. If
$\operatorname{Ann}_V R_1=\operatorname{Ann}_V R_2$, then
\[
 R_1\text{ is ordinary and }C_2\text{-cofinite}
 \quad\Longleftrightarrow\quad
 R_2\text{ is ordinary and }C_2\text{-cofinite}.
\]
Indeed, by Theorem~\ref{th:ideal} each side is equivalent to
$C_2$-cofiniteness of the contragredient $A'$ of the common
quotient $A=V/\operatorname{Ann}_V R_1=V/\operatorname{Ann}_V R_2$.

\item\label{rem:dualquotient} \emph{The role of the contragredient.}
One cannot replace $A'$ by $A$ in Theorem~\ref{th:ideal}\textup{(b)}.
In Section~\ref{sec:examples} we keep the ideal $S$ fixed and vary
the quotient by $S$ to construct two vertex operator algebras of
CFT type with infinite-dimensional $C_2$-quotients. One is finitely
strongly generated and the other is not finitely generated.
For each algebra $V$ and every integer $k\ge1$, Theorem~\ref{th:examples}
gives an automorphism $g$ of order $k$ and a faithful irreducible
ordinary $g$-twisted $V$-module $M$ such that both $M$ and $M'$
are $C_2$-cofinite. In the notation of Theorem~\ref{th:ideal},
faithfulness gives $A=V/\operatorname{Ann}_V M=V$. Hence, by
Theorem~\ref{th:ideal} and the construction of $V$,
\[
 \dim\bigl(A'/C_2(A')\bigr)<\infty,\qquad
 \dim\bigl(A/C_2(A)\bigr)=\infty.\tag*{\remarkendsymbol}
\]
\end{enumerate}
\end{remark}

\subsection*{Outline of the proofs}
Let $M$ be a $C_2$-cofinite irreducible ordinary $g$-twisted
module. One might try to pair $M$ with $M'$ by means of a twisted
intertwining operator. For lower-bounded generalized twisted
modules with commuting twists, Huang \cite[Theorem~4.1]{Huang}
proved a twisted version of Nahm's inequality. With his
positive-weight convention, the dimension of the $C_2$-quotient
of a generalized surjective product is bounded by the product
of the corresponding dimensions for the two factors.
For the pair $M,M'$, obtaining a finite bound in this way
already requires $C_2$-cofiniteness of $M'$.
See also Yang and Zhu \cite[Definition~3.6 and Theorem~A]{YZ}
for an estimate involving their $C_1$-spaces.

The contragredient action is given by the formula
\cite[(3.16)]{DLM}
\begin{equation}\label{eq:contra}
 \langle Y_{M'}(x,z)f,w\rangle
   =\langle f,Y_M(e^{zL(1)}(-z^{-2})^{L(0)}x,z^{-1})w\rangle .
\end{equation}
For example, if $g=1$ and $x$ is primary of weight $d$, the
transpose of $x_{-2}$ on $M'$ is $(-1)^d x_{2d}$ on $M$.
For a subspace $N\subseteq M'$, write
$N^\perp=\{w\in M:\langle f,w\rangle=0\text{ for all }f\in N\}$.
The natural pairing identifies the restricted dual of
$M'/C_2^{g^{-1}}(M')$ with $C_2^{g^{-1}}(M')^\perp\subseteq M$.
We use the finite codimension of $C_2^g(M)$ in $M$ to bound
the dimension of this orthogonal complement.

Let $w_1,\ldots,w_k$ be linearly independent homogeneous vectors
in $C_2^{g^{-1}}(M')^\perp$. Under the diagonal action
$w=(w_1,\ldots,w_k)$ generates
$M^{\oplus k}$, which is spanned by the vectors
$y_nw=(y_nw_1,\ldots,y_nw_k)$ (Lemma~\ref{lem:diagonal}
and Remark~\ref{rem:modes}\ref{rem:single}). The same mode $y_n$ acts in every coordinate. To bound
$k$, we estimate the weights of the states $y$ needed to span
a sufficiently large part of this direct sum.

For $A=V/\operatorname{Ann}_V M$, write $Z_M(t),Z_A(t)$ for the graded
dimensions at $e^{-t}$. We use weights relative to the lowest
weight for $M$ and the original weights for $A$. Section~\ref{sec:sim}
gives
\[
       k Z_M(t)\le B_1 e^{tJ_w} Z_A(t),\qquad
       Z_A(t)\le B_2 Z_M(t) \qquad (0<t\le1).
\]
The constants $B_1,B_2$ are independent of $k$ and of the tuple
$w$. Only $J_w$ depends on the tuple. We fix $w$, cancel
$Z_M(t)$ and let $t\downarrow0$ to obtain $k\le B_1B_2$.

The first inequality rests on two bounds on the degree
$e=\wt x-n-1$ of $x_n$. For the modes defining $C_2^g(M)$ we
have $e>\wt x$. We show in Section~\ref{sec:margin} that in
sufficiently high weights of $M$ we may require
$e>c\max\{\wt x,0\}$ for a fixed $c>1$. On the other hand,
$C_2^{g^{-1}}(M')^\perp\subseteq U_1(M')^\perp$, so
\eqref{eq:orthogonal} shows that every mode with
$e<-\max\{\wt x,0\}$ annihilates each $w_i$.
The constant-term identity of Section~\ref{sec:span} then
bounds $\wt y$. For the second inequality we bound the weights
needed to separate states of $A$ by matrix coefficients on $M$
(Section~\ref{sec:comparison}). Both arguments use the polynomial
dependence of the commutator \eqref{eq:poly} on $e$. We prove
convergence using finite truncations.

Section~\ref{sec:ideal} proves Theorem~\ref{th:ideal}.
To deduce \textup{(b)} from \textup{(a)}, we project the action
of $A$ on $R$ to the lowest weight space of $R$. Under \textup{(b)}
we construct the least nonzero ideal $S$ of $A$. Since $S'$ is
a quotient of $A'$, Theorem~\ref{th:main} gives
$C_j$-cofiniteness of $S$ as an $A$-module for all $j\ge1$.
For large $j$ we express $a_{-j}s$ with $a\in A$, $s\in S$
as a sum of terms $u_{-2}v$ with $u,v\in S$. This proves
\textup{(c)}. For the converse we restrict $R$ to a
$C_2$-cofinite vertex subalgebra which need not contain the
conformal vector.

\subsection*{Regularity}
Dong, Li and Mason \cite[Theorem~8.1(d)]{DLM} proved that
$g$-rationality implies $g^{-1}$-rationality. Regularity concerns
all weak twisted modules, on which $L(0)$ need not act
semisimply.

\begin{conjecture}\label{conj:inverse}
Let $V$ be a vertex operator algebra and $g$ an automorphism of
finite order. Then
\[
 V\text{ is }g\text{-regular}
 \quad\Longrightarrow\quad
 V\text{ is }g^{-1}\text{-regular}.
\]
\end{conjecture}

To study Conjecture~\ref{conj:inverse}, we consider the $C_j$-quotients
of finitely generated weak $g^{-1}$-twisted modules.

\Needspace{15\baselineskip}
\begin{theorem}\label{th:inverse}
Let $V$ be a vertex operator algebra and $g$ an automorphism of
finite order. Suppose that $V$ is $g$-regular. Let $R$ be a
finitely generated weak $g^{-1}$-twisted $V$-module.
With $U_c$ as in \eqref{eq:Uc}, we have
\[
 \dim\bigl(R/C_j^{g^{-1}}(R)\bigr)<\infty,\qquad
 \dim\bigl(R/U_c(R)\bigr)<\infty
 \qquad(j\in\Z_{\ge1},\ c\in\mathbb R,\ c\ge1).
\]
The subspace
\[
 K=\bigcap_{j\ge1}C_j^{g^{-1}}(R)
   =\bigcap_{j\ge2}C_j^{g^{-1}}(R)
   =\bigcap_{c\ge1}U_c(R)
\]
is a submodule of $R$. The quotient $R/K$ is a finite direct sum
of irreducible ordinary modules, and every homomorphism from $R$
to an ordinary module factors uniquely through $R/K$. For each such $j$ and $c$,
$C_j^{g^{-1}}(K)=U_c(K)=K$, and the projection induces
isomorphisms of vector spaces
\[
 R/C_j^{g^{-1}}(R)\cong (R/K)/C_j^{g^{-1}}(R/K),\qquad
 R/U_c(R)\cong (R/K)/U_c(R/K).
\]
These spaces are nonzero if and only if $K\ne R$, and $R$ is
ordinary if and only if $K=0$.
\end{theorem}

For irreducible $R$, either $R$ is ordinary or
$R=C_j^{g^{-1}}(R)$ for every $j\ge1$. Thus the remaining issue
is nonvanishing. For $g$-regular $V$, Corollary~\ref{cor:regular}
shows that $V$ is $g^{-1}$-regular if and only if
$R/C_2^{g^{-1}}(R)\ne0$ for every nonzero finitely generated weak
$g^{-1}$-twisted module $R$. Equivalently, the same ideals of $V$
occur as annihilators of irreducible weak modules for the two twists.

For $V$ of CFT type, Abe, Buhl and Dong \cite[Theorem~4.5]{ABD}
proved that regularity is equivalent to rationality together
with $C_2$-cofiniteness. Yamauchi \cite[Theorem~3.7]{Yam} proved
that $g$-rationality and $C_2$-cofiniteness imply $g$-regularity
for $V$ of CFT type. We remove this grading hypothesis and deduce
regularity for both twists. For simple $V$ admitting a nonzero
weak $g$-twisted module we also deduce $g$-rationality and
$C_2$-cofiniteness from $g$-regularity (Corollary~\ref{cor:simplereg}).

\subsection*{Graded dimensions and quantum dimensions}
Let $M$ be a $C_2$-cofinite irreducible ordinary $g$-twisted
module and set $A=V/\operatorname{Ann}_V M$. In
Section~\ref{sec:characters} we apply the permutation
construction of Barron, Dong and Mason \cite[Theorem~3.9]{BDM}
to the least nonzero ideal $S$ of $A$. The resulting twisted
$A^{\otimes k}$-module has graded dimension $Z_S(t/k)$, where
the weights of $S$ are measured from its lowest weight.
Comparison with $Z_A(t)^k$ gives
$\log Z_A(t/k)=k\log Z_A(t)+O(1)$ for each fixed $k\ge2$.
We deduce in Theorem~\ref{th:scale} that
\[
       \log Z_M(t)=a/t+O(1),\qquad \log Z_A(t)=a/t+O(1)
                                          \qquad(t\downarrow0),
\]
with the same $a\ge0$, positive unless $A=\C\vac$.

Suppose that $V$ is simple, $C_2$-cofinite and of CFT type.
In the asymptotic formula of Arakawa, van Ekeren and Moreau
\cite[Definition~2.1 and Proposition~2.6]{AEM} for irreducible
ordinary characters, a power $t^{w/2}$ contributes
$(w/2)\log t$ to the logarithm. Our bounded remainder therefore
forces the asymptotic weight $w$ to vanish. By Miyamoto's cyclic
orbifold theorem \cite[Main Theorem]{MiO} this applies also to
$V^g$.

Decomposing an irreducible weak $g$-twisted module $M$ by
weights modulo $\Z$, we prove that $\chi_M(iy)/\chi_V(iy)$
has a finite, strictly positive limit as $y\downarrow0$
(Corollary~\ref{cor:qdim}). Under stronger hypotheses, Dong, Ren and Xu
\cite[Proposition~4.1 and Theorem~4.4]{DRX} give an $S$-matrix
formula for this quantum dimension and restrict its possible values.
For the cyclic group $\langle g\rangle$, our proof of existence
and strict positivity requires neither rationality of $V^g$
nor positivity of nonvacuum conformal weights.

\section{Products of modes on a fixed vector}\label{sec:span}

In Sections~\ref{sec:span}--\ref{sec:sim}, $M$ denotes a
$C_2$-cofinite irreducible ordinary $g$-twisted $V$-module.
In arguments involving $M$ we replace $V$ throughout these
sections by $V/\operatorname{Ann}_V M$, so that $M$ is faithful.
Indeed, the annihilator is a graded $g$-stable ideal by the twisted Jacobi
identity and equivariance. By \eqref{eq:contra} it annihilates $M'$
as well. Homogeneous eigenvectors lift through the quotient, so
the $C_j$-spaces are unchanged. We retain $\ell$ as a period of the
induced automorphism, whose order may be smaller. The assertions
about arbitrary weak twisted modules $W$ do not require this
reduction or the existence of $M$.

\subsection*{Weights and degrees}
Write $V=\bigoplus_{d\ge-D}V_d$ with $D\in\Z_{\ge0}$ and set
$T=L(-1)$. By irreducibility the
weights of $M$ lie in a single coset of $\ell^{-1}\Z$. Let $h$
be the lowest weight of $M$. Following \cite[(3.14)]{DLM}, we
write $M(r)=M_{(h+r)}$ for $r\in\ell^{-1}\Z_{\ge0}$ and put $M(r)=0$
otherwise. Each nonzero vector in $M(r)$ has weight $h+r$ and
degree $r$. For $u\in\mathbb R$ we set
\[
 M_{\le u}=\bigoplus_{\substack{r\in\ell^{-1}\Z_{\ge0}\\ r\le u}}M(r),
 \qquad
 V_{\le u}=\bigoplus_{\substack{d\in\Z\\ d\le u}}V_d .
\]
We thus truncate $M$ by degree and $V$ by weight. We extend
each functional on $M(r)$ by zero on the other weight spaces.

For $x\in V_d\cap V^\alpha$ the degree of $x_n$ is $d-n-1$
\cite[(4.7) and Lemma~5.2]{DLM}. It will be convenient to index
a mode by its degree, writing
\[
  o_e(x)=x_{d-1-e},\qquad
  [L(0),o_e(x)]=e\,o_e(x),\qquad o_e(x)M(r)\subseteq M(r+e).
\]
We follow the notation of \cite[before Lemma~3.2]{DLMn}.
For a fixed eigenvector $x$ the allowed degrees are
$e\in-\alpha+\Z$ on $M$ and $e\in\alpha+\Z$ on $M'$. In
particular, successive allowed degrees differ by one even
when $\ell>1$. A \emph{word} is an ordered product
of modes. Its total degree is the sum of the degrees of its factors.
The empty word has degree zero and acts as the identity.

\subsection*{A constant-term identity}
On a weak $g$-twisted $V$-module $W$, let $m,n$ be allowed
indices for the homogeneous $g$-eigenvectors $x,y$, respectively.
For $j\in\Z$, the twisted Jacobi identity \cite[(3.4)]{DLM}
in component form reads
\begin{equation}\label{eq:bor}
 \sum_{i\ge0}\binom mi(x_{j+i}y)_{m+n-i}
 =\sum_{i\ge0}(-1)^i\binom ji
 \big(x_{m+j-i}y_{n+i}-(-1)^j y_{n+j-i}x_{m+i}\big).
\end{equation}
On a fixed $w\in W$ both sums are finite. Indeed, lower
truncation gives $x_{j+i}y=0$ and $y_{n+i}w=x_{m+i}w=0$ for
large $i$. Take $j=0$ and $j=-1$, replacing $m$ by $m+1$ in
the latter case. We obtain
\begin{align}
 [x_m,y_n]&=\sum_{i\ge0}\binom mi(x_i y)_{m+n-i},
                                                 \label{eq:comm}\\
 x_m y_n&=\sum_{i\ge0}\binom{m+1}i(x_{-1+i}y)_{m+1+n-i}
     -\sum_{i\ge1}(x_{m-i}y_{n+i}+y_{n-i}x_{m+i}).
                                                 \label{eq:split}
\end{align}

All terms in each identity have the same total degree. For example,
in \eqref{eq:comm} the state $x_i y$, when nonzero, has weight
$\wt x+\wt y-i-1$, while the mode $(x_i y)_{m+n-i}$ has degree
$\deg x_m+\deg y_n$.

Weak associativity expresses $x_m y_n w$ as a sum of single
modes on $w$. See Huang and Yang \cite[Proposition~2.1]{HY}
in the untwisted case and Yang
\cite[Theorem~2.1 and Lemma~2.8]{Yang} for a related residue
formula. For longer words we need a weight bound in terms of
truncation on $w$ alone. If the prescribed bounds do not give
truncation, we keep track of the rightmost mode in each remainder.
The strict inequality on its degree will allow us to lower the
filtration degree in Lemma~\ref{save} by absorbing this mode into
the input vector.

\begin{lemma}[Reduction to single modes]\label{single}
Let $W$ be a weak $g$-twisted $V$-module, $w\in W$, and
$X=x^1_{r_1}\cdots x^k_{r_k}$ a word of total degree $s$, where
$x^i\in V_{d_i}\cap V^{\alpha_i}$. Fix $a_1,\ldots,a_k\in\mathbb R$.
Suppose that $w$ satisfies the \emph{vanishing hypothesis}
\[
  o_e(x^i)w=0
  \qquad (1\le i\le k,\quad e\in-\alpha_i+\Z,\quad e<a_i).
\]
Then
\begin{equation}\label{singlebound}
      Xw\in\Span\{o_s(y)w:\wt y\le s+\textstyle\sum_i(d_i-a_i)\}.
\end{equation}
For $k\ge1$, even without the vanishing hypothesis,
\eqref{singlebound} holds modulo the span of all $X'w$ with
\[
 \begin{gathered}
  X'=o_{e_{\sigma(1)}}(x^{\sigma(1)})\cdots
     o_{e_{\sigma(k)}}(x^{\sigma(k)}),
  \qquad \sigma\in S_k,\\
  e_i\in-\alpha_i+\Z\quad(1\le i\le k),\qquad
  \sum_{i=1}^k e_i=s,\qquad e_{\sigma(k)}<a_{\sigma(k)}.
 \end{gathered}
\]
\end{lemma}
\begin{proof}
For the empty word use $\vac_{-1}$. We reduce a nonempty word
from right to left. For a factor $x_r$ with bound $a$, take the least
allowed $m>\wt x-1-a$. Since the allowed indices form a coset
of~$\Z$, we have $r-m\in\Z$ and $m\le\wt x-a$. Moreover,
$\deg x_{m+i}<a$ for all $i\ge0$. Define
\[
       \op_{r,m}(x,z)=\sum_{i\ge0}(-1)^i\binom{r-m}{i}z^i x_{r-i}.
\]
Set $j=r-m$ in \eqref{eq:bor}, multiply by $z^{-n-1}$ and sum over
$n$. We obtain
\begin{equation}\label{CT}
\begin{aligned}
 \op_{r,m}(x,z)Y_W(y,z)w
   &=\sum_{i\ge0}\binom mi z^{m-i}Y_W(x_{j+i}y,z)w\\
   &\quad+(-1)^j\sum_{i\ge0}(-1)^i\binom ji
                            z^{j-i}Y_W(y,z)x_{m+i}w .
\end{aligned}
\end{equation}
On the left, each coefficient involves only finitely many
$x_{r-i}$ since $Y_W(y,z)w$ has powers of $z$ bounded below.
On the right, $x_{j+i}y$ and $x_{m+i}w$ vanish for large $i$.
Under the vanishing hypothesis, $x_{m+i}w=0$ for every $i\ge0$,
since $\deg x_{m+i}<a$. Thus the second sum in \eqref{CT}
vanishes identically.

Take the constant term of
$\op_{r_1,m_1}(x^1,z)\cdots\op_{r_k,m_k}(x^k,z)Y_W(\vac,z)w$.
It is $Xw$, since each factor has only nonnegative powers of $z$.
Apply \eqref{CT} from right to left. Taking the first sum at every
step gives a finite linear combination of terms $z^\beta Y_W(y,z)w$
with $\beta\le\sum_i m_i$. Their constant terms are $y_{\beta-1}w$.
The mode $y_{\beta-1}$
has degree $s$, since \eqref{eq:bor} preserves total degree.
Thus $\wt y=s+\beta\le s+\sum_i(d_i-a_i)$.
This proves \eqref{singlebound} under the vanishing hypothesis.

Suppose now that the vanishing hypothesis fails. It remains
to consider the terms in which we use the second sum in \eqref{CT}.
For each such term, we stop the reduction at the first use of
this sum. If this occurs at $x^p_{r_p}$, the rightmost mode is
$x^p_{m_p+i}=o_{e_p}(x^p)$ for some $i\ge0$, with
$e_p=d_p-1-m_p-i<a_p$.
To expand the modes of the iterated states to its left, we solve
\eqref{eq:bor} for the term with $i=0$ on the left. The remaining
iterates have indices $j+i>j$, so descending induction on $j$,
starting from $x_jy=0$ for large $j$, expresses every mode of
$x_jy$ on a fixed vector as a finite sum of products of modes
of $x$ and $y$. Repeating this expansion preserves the total
degree and the rightmost mode. Thus each constant term is a
linear combination of vectors $X'w$ of the stated form with
$\sigma(k)=p$.
\end{proof}

\begin{remark}\label{rem:modes}
Let $W$ be a weak $g$-twisted $V$-module and fix $w\in W$.
\begin{enumerate}[label=\textup{(\alph*)},leftmargin=2.3em,
                  listparindent=\parindent,parsep=0pt]
\item\label{rem:single} \emph{Spanning by single modes.}
The coefficients of $Y_W(y,z)w$ as $y$ ranges over $V$ span the submodule
$\langle w\rangle_V$ generated by $w$. More precisely,
\[
 \langle w\rangle_V
   =\Span\{x^1_{r_1}\cdots x^k_{r_k}w:k\ge0\}
   =\Span\{y_nw:y\in V^\alpha,\ n\in\alpha+\Z\},
\]
where $x^i\in V_{d_i}\cap V^{\alpha_i}$, $r_i\in\alpha_i+\Z$
and $y$ is homogeneous. Here $\alpha_1,\ldots,\alpha_k,\alpha$
range over $[0,1)\cap\ell^{-1}\Z$.

For the first equality, the span of all words applied to $w$
contains $w=\vac_{-1}w$ and is stable under every mode.
Conversely, every submodule containing $w$ contains this span.

For the second equality, fix a word $X=x^1_{r_1}\cdots x^k_{r_k}$
of degree $s$. By lower truncation, choose $m_i\in\alpha_i+\Z$
such that $x^i_{m_i+h}w=0$ for all $h\in\Z_{\ge0}$. Set
$a_i=d_i-m_i$. Since $d_i-1-a_i=m_i-1$, this $m_i$ is precisely
the least allowed index greater than $d_i-1-a_i$, as in the proof
of Lemma~\ref{single}. For $e\in-\alpha_i+\Z$ we have
\[
  e<a_i \quad\Longrightarrow\quad d_i-1-e\in m_i+\Z_{\ge0}
  \quad\Longrightarrow\quad o_e(x^i)w=0.
\]
Thus all remainders $X'w$ vanish, and \eqref{singlebound} gives a finite sum
\[
  Xw=\sum_j c_j y^j_{n_j}w,\qquad
  \deg y^j_{n_j}=s,\qquad
  \wt y^j\le s+\textstyle\sum_i(d_i-a_i).
\]
The reverse inclusion follows by taking $k=1$. In particular,
if $W$ is irreducible, the vectors $y_nw$ span $W$ for each
fixed $0\ne w\in W$.

\Needspace{8\baselineskip}
\item\label{rem:ideal} \emph{Modes of an ideal.}
Let $I$ be an ideal of $V$. In~\ref{rem:single}, if $k\ge1$ and
$x^k\in I$, we may take $y^j\in I$ for every $j$, with
$\deg y^j_{n_j}=s$ and the same bound on $\wt y^j$.

To see this, follow a single term as we apply \eqref{CT} from
right to left. We start with
$Y_W(\vac,z)w=w$, so the first application of \eqref{CT} has
$x=x^k$ and $y=\vac$. Put $u_{k+1}=\vac$. At the factor $x^p_{r_p}$,
the summand indexed by $i_p\ge0$ in the first sum replaces the
state $u_{p+1}$ by
\[
  u_p=x^p_{q_p}u_{p+1},\qquad
  q_p=r_p-m_p+i_p\in\Z \qquad(p=k,\ldots,1).
\]
Since $I$ is stable under $T$, the creation identity
$Y(x^k,z)\vac=e^{zT}x^k$ gives $u_k=x^k_{q_k}\vac\in I$.
Each subsequent mode preserves $I$, so
$u_1=x^1_{q_1}\cdots x^k_{q_k}\vac\in I$. It follows that
\[
  \Span\{y_nw:y\in I\cap V^\alpha,\ n\in\alpha+\Z,
                     \alpha\in[0,1)\cap\ell^{-1}\Z\}
\]
is a submodule of $W$. Indeed, applying any mode to $y_nw$
gives a word whose rightmost state $y$ lies in $I$.

\item\label{rem:grading} \emph{Vertex algebras without a conformal vector.}
The spanning assertions in~\ref{rem:single} and~\ref{rem:ideal}
remain valid without a conformal vector.
As in~\ref{rem:single}, for each $g$-eigenvector $x^i$
choose an allowed index $m_i$ by lower truncation so that
$x^i_{m_i+h}w=0$ for all $h\in\Z_{\ge0}$. This condition alone
makes the second sum in \eqref{CT} vanish at each step. We can
therefore iterate \eqref{CT} and take the constant term without
introducing the bounds $a_i=d_i-m_i$ or using a grading.

To preserve the total degree and retain the weight bound in
\eqref{singlebound}, it suffices that $g$ preserve a $\Z$-grading
of $V$ for which $\vac\in V_0$ and
$(V_p)_nV_q\subseteq V_{p+q-n-1}$ for all $n\in\Z$.
No grading of $W$ is required.\remarkend
\end{enumerate}
\end{remark}

\subsection*{The subspaces used in the proof}
For a weak twisted module $W$
whose twisting automorphism has period $\ell$ and for $c\ge1$,
put
\begin{equation}\label{eq:Uc}
       p(x)=\max\bigl\{\wt x,\tfrac{1}{2\ell}\bigr\},\qquad
       U_c(W)=\sum_{x,\,e>c p(x)}o_e(x)W .
\end{equation}
Since $e\in\ell^{-1}\Z$, the inequality $e>p(x)$ is equivalent
to $e>0$ and $e>\wt x$ together.
The inequality $e>\wt x$ alone defines $C_2$. In particular,
$U_1(W)$ is the sum of the images of the modes of positive
degree in the definition of $C_2$.

\begin{proposition}\label{prop:deep}
Let $g$ be an automorphism of $V$ of finite order and let $M$
be a $C_2$-cofinite irreducible ordinary $g$-twisted $V$-module.
Then
\[
       \dim\bigl(W/U_c(W)\bigr)<\infty
           \qquad(W=M,M',\quad c\in\mathbb R,\ c\ge1).
\]
\end{proposition}

To deduce Theorem~\ref{th:main}, take $(W,\sigma)=(M,g)$ or
$(M',g^{-1})$. For $j\ge2$ and $c\ge1+2\ell(j-2)$, we have
$cp(x)\ge p(x)+j-2\ge\wt x+j-2$. Thus $e>cp(x)$ implies
$n=\wt x-1-e<1-j$, so $U_c(W)\subseteq C_j^\sigma(W)$.

For $j=1$ we claim that $U_1(W)\subseteq C_1^\sigma(W)$.
Let $d=\wt x$ and $e>p(x)$. If $d>0$, the mode
$o_e(x)=x_{d-1-e}$ already has negative index. If $d\le0$,
then $T^{1-d}x\in V_1$ and the translation property gives
\[
    (T^{1-d}x)_{-e}=\biggl(\prod_{i=0}^{-d}(e+i)\biggr)o_e(x).
\]
Since $T$ commutes with $\sigma$ and $e>0$, the index $-e$
is allowed and negative, and the scalar on the right is nonzero.
Thus $o_e(x)W\subseteq C_1^\sigma(W)$ in either case.

For the reverse implication in Theorem~\ref{th:main}, suppose
that $M'$ is $C_2$-cofinite. Applying Proposition~\ref{prop:deep}
to $M'$ with $g^{-1}$ in place of $g$ gives $C_2$-cofiniteness
of $M''$ and hence of $M$, since $M''\cong M$.

We now reduce the proof of Proposition~\ref{prop:deep} to showing
that the orthogonal complement $U_c(M')^\perp$ in $M$ is finite
dimensional for each $c\ge1$. We bound its dimension in
Section~\ref{sec:sim}.

For $\wt x=d$, the contragredient formula \eqref{eq:contra} gives
\begin{equation}\label{eq:op}
   o_e^{M'}(x)^{\mathrm t}
          =(-1)^d\sum_{i\ge0}\frac{1}{i!}\,o_{-e}^{M}(L(1)^i x),
\end{equation}
where $\mathrm t$ denotes transposition with respect to the
natural pairing. The sum is finite since $L(1)^i x=0$ for
$i>d+D$. As the weight spaces are finite dimensional, evaluation
identifies $M$ with $M''$ as a graded space. This identification
respects the module actions by \eqref{eq:op} applied twice and
$\sum_{i+j=k}(-1)^i/(i!j!)=\delta_{k,0}$.

The contragredient $M'$ is an irreducible ordinary $g^{-1}$-twisted
$V$-module \cite[p.~5]{DJX}. It is also faithful, since
$\operatorname{Ann}_V M'$ annihilates $M''\cong M$.

For $e>cp(x)$ the same strict inequality holds with $x$ replaced
by any nonzero $L(1)^i x$. The term with $i=0$ in \eqref{eq:op}
is $(-1)^d o_{-e}^M(x)$, and all other states have weight
strictly less than $d$. Induction on $d$, starting at $-D$, gives
\begin{equation}\label{eq:orthogonal}
 U_c(M')^\perp
   =\{w\in M:o_{-e}(x)w=0\text{ whenever }e>c p(x)\}.
\end{equation}
Here and below orthogonal complements are taken with respect
to the pairing of a module with its restricted dual.
Thus $U_c(M')^\perp$ is the restricted dual of $M'/U_c(M')$.
It suffices to prove $\dim U_c(M')^\perp<\infty$ for all $c\ge1$.
Since $U_1(M')\subseteq C_2^{g^{-1}}(M')$, the case $c=1$ then
shows that $M'$ is $C_2$-cofinite. We may therefore interchange
$M$ and $M'$ and replace $g$ by $g^{-1}$.

\subsection*{Weight restrictions in the definition of cofiniteness}
Fix $j\ge2$. For $a=0$ or $j-1$ put
\[
   P_a(W)=\sum_{n<1-j,\ \deg x_n>a} x_n W
         =\sum_\alpha\sum_{\substack{x\in V^\alpha\\
                                  \wt x>a+1-j}}x_{\alpha-j}W .
\]
Indeed, for $n=\alpha-j-m$ with $m\in\Z_{\ge0}$, the degree
of $x_n$ exceeds $a$ precisely when $\wt x+m>a+1-j$, and
$x_n$ is a nonzero scalar multiple of $(T^m x)_{\alpha-j}$.
Thus $P_{j-1}(W)$ uses only states of positive weight,
as in \cite[Definition~3.1]{Huang}. For $g=1$, $P_0(W)$ is
Miyamoto's $C_j$-space \cite[Definition~1]{MiF}. For $j=2$
we have $P_0(W)=U_1(W)$ for every twist.

\Needspace{8\baselineskip}
\begin{proposition}\label{prop:positive}
Let $g$ be an automorphism of $V$ of finite order and $j\ge2$
an integer. For every weak $g$-twisted $V$-module $W$, the three
subspaces $P_{j-1}(W)\subseteq P_0(W)\subseteq C_j^g(W)$
are of finite codimension if any one of them is. More precisely,
there is a constant $K=K(V,g,j)$ such that
\[
  \dim\bigl(W/P_{j-1}(W)\bigr)
          \le K\dim\bigl(W/C_j^g(W)\bigr)
\]
whenever the right side is finite.
\end{proposition}

\begin{proof}
We pass first from $C_j^g(W)$ to $P_0(W)$, then from $P_0(W)$
to $P_{j-1}(W)$. At each step a fixed finite list of words
applied to representatives for the smaller quotient will span
the larger~quotient.

Consider words $X=x^1_{n_1}\cdots x^k_{n_k}$ with $n_i<1-j$.
Write $d_i=\wt x^i$ and $e_i=\deg x^i_{n_i}$. Set
$E=\sum_i(e_i-d_i)$ and $s=\sum_i e_i$. We will prove two inclusions,
\begin{equation}\label{eq:positivewords}
   XW\subseteq P_0(W)\quad\text{if }E>D,\qquad
   XW\subseteq P_{j-1}(W)\quad\text{if }s>j-1 .
\end{equation}
We argue by induction on the length of $X$. Neither hypothesis
holds for the empty word. For either choice of $a$, move any
factor of degree greater than $a$ to the left, where its image
lies in $P_a(W)$. Each commutator term in \eqref{eq:comm} shortens
the word, keeps the indices below $1-j$, preserves $s$ and
increases $E$ by $i+1$. The induction hypothesis therefore
applies to these terms. It remains to treat $e_i\le a$ for all $i$.

Let $\pi:W\to W/P_a(W)$ be the projection. We derive a
counterpart of \eqref{CT} by composing with $\pi$ on the left. For a
factor $x_r$ of $X$ write $d=\wt x$, $r=\alpha-j-u$ with
$u\in\Z_{\ge0}$ and put
\[
        q=d-a-2+\alpha,\qquad b=q-r,\qquad
        \mathcal R_{r,q}(x,z)=
           \sum_{i\ge0}(-1)^i\binom bi z^{-i}x_{r+i}.
\]
Since $d+j+u-1-\alpha\le a$, we have $d+u\le a+1-j$.
Thus $q<1-j$ and $\deg x_q=a+1-\alpha>a$, so
$\pi x_{q-i}=0$ for all $i\ge0$. Taking $(m,n,j)=(r,n,b)$
in \eqref{eq:bor}, composing with $\pi$, multiplying by
$z^{-n-b-1}$ and summing over $n$ gives
\[
   \pi Y_W(y,z)\mathcal R_{r,q}(x,z)
       =(-1)^{b+1}\sum_{i\ge0}\binom ri z^{r-b-i}
                         \pi Y_W(x_{b+i}y,z).
\]
For fixed $y$, we have $\pi y_n=0$ as a map on $W$ whenever
$n<1-j$ and $\wt y-n-1>a$, by the definition of $P_a(W)$.
Thus $\pi Y_W(y,z)$ has powers of $z$ bounded above, so each
coefficient on the left is a finite sum. The sum on the right
is finite since $x_{b+i}y=0$ for large $i$.

Start with $\pi Y_W(\vac,z)$ and multiply on the right by
the series $\mathcal R_{n_i,q_i}(x^i,z)$ in the order of $X$.
The constant term is $\pi X$. Applying the last identity
successively expresses it as a sum of $\pi o_s(y)$, since
total degree is preserved. At each step the weight of the
iterated state increases by at most $d-b-1=a+1-j-u$.
For $a=0$ this is at most $-(\deg x_r-d)$, so $\wt y\le-E$.
If $E>D$, no such state exists. For $a=j-1$ it is nonpositive,
so $\wt y\le0$. If $s>j-1$, the index $\wt y-1-s$ is below
$1-j$ and $\pi o_s(y)=0$. This proves \eqref{eq:positivewords}.

\Needspace{9\baselineskip}
Suppose $C_j^g(W)$ has finite codimension and choose a
finite-dimensional complement $F$ in $W$. Substitute $W=F+C_j^g(W)$
successively for $W$ in each remaining term $XW$. After $\ell D+1$
steps we obtain words of length at most $\ell D$ acting on $F$
and words of length $\ell D+1$
acting on $W$. The latter have $E>D$ since $e_i-d_i\ge1/\ell$
for each $i$. By \eqref{eq:positivewords} they vanish modulo
$P_0(W)$. For the shorter words,
the commutator argument above allows us to assume $e_i\le0$.
Only finitely many modes of basis vectors are needed, since
$-D\le d_i<e_i\le0$, $e_i\in\ell^{-1}\Z$ and the weight spaces
of $V$ are finite dimensional. Thus $W=F_0+P_0(W)$, where $F_0$
is spanned by a fixed finite list of words in modes of
nonpositive degree applied to $F$.

Repeat the substitution using $P_0(W)$, now with modes of
positive degree. Words of length $\ell(j-1)+1$ have $s>j-1$.
Modulo $P_{j-1}(W)$ it therefore suffices to apply to $F_0$
words of total degree at most $j-1$ in modes of positive degree
with indices below $1-j$. Again the list is finite, since
$-D\le d_i<e_i\le j-1$. Both lists, including the empty word,
can be chosen independently of $W$. Since
$\dim F=\dim\bigl(W/C_j^g(W)\bigr)$, we may take $K$ to be the
product of the numbers of words in the two lists.
\end{proof}

\Needspace{6\baselineskip}
\begin{remark}\label{rem:strict}
Take $j=2$ in Proposition~\ref{prop:positive}.
\begin{enumerate}[label=\textup{(\alph*)},leftmargin=2.3em,
                  listparindent=\parindent,parsep=0pt]
\item\label{rem:c2c1} \emph{From $C_2$-cofiniteness to $C_1$-cofiniteness.}
Every $C_2$-cofinite weak $g$-twisted $V$-module $W$ is
$C_1$-cofinite. Indeed, $P_1(W)\subseteq C_1^g(W)$ since the
modes $x_{\alpha-2}$ defining $P_1(W)$ satisfy $\wt x>0$
and $\alpha-2<0$. Hence
\[
  \dim\bigl(W/C_1^g(W)\bigr)
  \le \dim\bigl(W/P_1(W)\bigr)
  \le K(V,g,2)\dim\bigl(W/C_2^g(W)\bigr).
\]

\Needspace{6\baselineskip}
\item\label{rem:strictincl} \emph{Strict inclusions.}
Both inclusions $P_1(W)\subseteq P_0(W)\subseteq C_2^g(W)$
can be strict.
On the lattice vertex operator algebra $V_{\Z\alpha}$ with
$(\alpha,\alpha)=2$ take the conformal vector
$\omega+\alpha(-2)\vac$ as in \cite[Theorem~3.1]{DM}.
The new grading operator is $L(0)-\alpha(0)$ and the lowest
weight in charge $m\alpha$ is $m^2-2m$. Thus for this algebra $V$,
\[
       V_{-1}=\C e^\alpha,\qquad
       V_0=\C\vac\oplus\C Te^\alpha\oplus\C e^{2\alpha}.
\]
The input weights in a product $x_{-2}y$ of weight zero must be
$-1$ and $0$. Charges add and $\vac_{-2}=0$. Moreover,
\[
    (e^\alpha)_{-2}\vac=Te^\alpha,\qquad
    (Te^\alpha)_{-2}e^\alpha=2(e^\alpha)_{-3}e^\alpha=2e^{2\alpha},
\]
using the trivial lattice cocycle. Thus the
intersections of $P_1(V)$, $P_0(V)$ and $C_2(V)$ with $V_0$
have dimensions $0,1,2$, respectively.\remarkend
\end{enumerate}
\end{remark}

The quotient $M/C_2^g(M)$ is graded and finite dimensional,
so $M=M_{\le b}+C_2^g(M)$ for some $b\in\ell^{-1}\Z_{\ge0}$.
Choose homogeneous lifts in $M_{\le b}$ of a basis of this quotient.
Their span $F\subseteq M_{\le b}$ satisfies $M=F\oplus C_2^g(M)$. The proof of Proposition~\ref{prop:positive}
gives $M=F_0+P_0(M)$, where $F_0$ is spanned by words in modes
of nonpositive degree applied to $F$. Thus $F_0\subseteq M_{\le b}$.
Projecting onto $M(r)$ for $r>b$ and using $P_0(M)=U_1(M)$, we obtain
\begin{equation}\label{b}
             M(r)=\sum_{x,\,e>p(x)}o_e(x)M(r-e)\qquad(r>b).
\end{equation}

\section{Matrix coefficients and weight bounds}\label{sec:comparison}

Let $\overline M=\prod_{r\in\ell^{-1}\Z_{\ge0}}M(r)$ be the formal completion
of $M$ and let $\pi_r$ denote projection onto $M(r)$. For $y\in V$,
we define $\Phi_y=Y_M(y,1):M\longrightarrow\overline M$
componentwise. On $M(j)$ the component $\pi_r\Phi_y$ is a
finite sum, with at most one mode for each homogeneous
eigencomponent of $y$. No convergence at $z=1$ is required.
Each $o_v(x)$ extends to~$\overline M$ by
$\pi_r o_v(x)=o_v(x)\pi_{r-v}$, taking $\pi_s=0$ for
$s\notin\ell^{-1}\Z_{\ge0}$. For $\wt x=d$ and every allowed degree $v$,
the commutator formula \eqref{eq:comm} gives
\begin{equation}\label{eq:poly}
       [o_v(x),\Phi_y]=\sum_{i\ge0}\binom{d-1-v}{i}\Phi_{x_i y}.
\end{equation}
Only finitely many $x_i y$ are nonzero. Thus every matrix
coefficient of the commutator is polynomial in $v$ on the
allowed coset of $\Z$. We use finite differences to generate
$M$ from finitely many weight spaces by positive-degree modes
of finitely many states. We then count zeros of these polynomials
to compare $\dim V_{\le u}$ with the dimensions of the graded
pieces of $M$.

\Needspace{10\baselineskip}
\begin{lemma}\label{finite}
There is a finite set $\cF$ of homogeneous $g$-eigenvectors in
$V$ such that
\[
       M(r)=\sum_{x\in\cF,\,e>0}o_e(x)M(r-e)
                       \qquad\text{for all sufficiently large }r .
\]
In particular $\dim M(r)$ grows at most exponentially in $r$.
\end{lemma}
\begin{proof}
If $\dim M<\infty$, take $\cF=\varnothing$. Otherwise let $x$ be
a homogeneous eigenvector of weight $d$ and let $y$ be homogeneous.
Our aim is to retain only terms of weight less than $\wt y$
in the commutator \eqref{eq:poly}. Since $\wt(x_i y)=d+\wt y-i-1$
when $x_i y\ne0$, it suffices to eliminate the terms with $i<d$.
Taking the $k$th finite difference in the mode index $n$, with
$k=\max\{0,d\}$, gives
\[
 \dif(x,n):=\sum_{j=0}^k(-1)^j\binom kj x_{n+j},\qquad
 [\dif(x,n),\Phi_y]=(-1)^k\sum_{i\ge k}\binom n{i-k}\Phi_{x_i y}.
\]
Every nonzero $x_i y$ in this sum has weight less than $\wt y$.
Moreover, if $\deg x_n>p(x)$, all modes in $\dif(x,n)$ have
positive degree since $p(x)\ge k$.

We work up to degree $b+2$ to accommodate the term $L(-2)$
in $\dif(\omega,-1)$ below. For each $b<r\le b+2$ choose a
basis of $M(r)$ consisting of vectors $x_nu$ from \eqref{b}.
Take for $\cF$ the states occurring in these bases together with
$\omega$. Replacing $x_nu$
by $\dif(x,n)u$ adds only terms of lower degree. In order of
increasing degree, this change of vectors is triangular with
diagonal entries one modulo $M_{\le b}$. The new vectors therefore
span a complement to $M_{\le b}$ in $M_{\le b+2}$. Let
$R:M_{\le b+2}\to M_{\le b}$ be the projection along this complement.

Suppose $0\ne\eta\in M(H)^*$ vanishes on the images of all
positive-degree modes of states in $\cF$. Since any nonzero
vector in $M_{\le b}$ generates $M$, Remark~\ref{rem:modes}\ref{rem:single}
gives a homogeneous $g$-eigenvector $y$ with
$(\eta\Phi_y)|_{M_{\le b+2}}\ne0$.
Choose such a $y$ of least weight. For each chosen $x_nu$, the
weight decrease in the commutator gives
$\eta[\dif(x,n),\Phi_y]u=0$. Since $\eta\dif(x,n)=0$, we have
$\eta\Phi_y\dif(x,n)u=0$. Thus
\[
         (\eta\Phi_y)|_{M_{\le b+2}}=\varphi R,\qquad
                   0\ne\varphi=(\eta\Phi_y)|_{M_{\le b}} .
\]
Now $B=\dif(\omega,-1)=L(-2)-2L(-1)+L(0)$ maps $M_{\le b}$
into $M_{\le b+2}$. For $u\in M_{\le b}$, minimality of $\wt y$
again gives $\eta[B,\Phi_y]u=0$. Since $\omega\in\cF$, we have
$\eta B=(h+H)\eta$. Hence
\[
 \varphi(RBu)=\eta\Phi_y Bu=\eta B\Phi_y u=(h+H)\varphi(u).
\]
The endomorphism $(RB)|_{M_{\le b}}$ is independent of $H$ and $\eta$.
Its spectrum is finite, so such a functional can exist for
only finitely many $H$. This proves the spanning assertion.

Iteration terminates because the degree drops by at least
$1/\ell$ at each step. It leaves finitely many initial weight
spaces.
A word of total degree $m/\ell>0$ in positive-degree modes of
$\cF$ is determined by a composition of $m$ with parts labeled
by $\cF$. There are $\lvert\cF\rvert(1+\lvert\cF\rvert)^{m-1}$
such compositions, proving the bound.
\end{proof}

\Needspace{6\baselineskip}
\begin{lemma}\label{lem:zero}
For $M$ as above, faithful over $V$, the map
$y\mapsto\pi_0\Phi_y$ from $V$ to $\Hom_\C(M,M(0))$ is injective.
\end{lemma}
\begin{proof}
Let $K$ be the kernel. For $y\in K$ and $v>0$ both terms in
$\pi_0[o_v(x),\Phi_y]$ vanish. The binomial polynomials in
\eqref{eq:poly} have distinct degrees. Since there are infinitely
many positive allowed degrees, $x_i y\in K$ for all $i\ge0$.

Let $N$ be the span of the spaces $\pi_r\Phi_y M$ for $y\in K$
and $r\in\ell^{-1}\Z_{\ge0}$. For any allowed $v$ we have
\[
 o_v(x)\pi_r\Phi_y
   =\pi_{r+v}\bigl(\Phi_y o_v(x)+[o_v(x),\Phi_y]\bigr).
\]
By \eqref{eq:poly} the image lies in $N$. Thus $N$ is a
submodule with zero component in $M(0)$, so $N=0$.
Taking $x=\omega$ and $i=1$ gives $L(0)K\subseteq K$, so it
suffices to consider homogeneous $y\in K$. For such $y$,
$r-j$ determines the mode index and hence the eigencomponent
of $y$ contributing to $\pi_r\Phi_y|_{M(j)}$. All modes of
$y$ therefore vanish on $M$, and faithfulness gives $K=0$.
\end{proof}

For each nonzero state $y$, we bound the minimum of $r+aj$ over
all pairs $(r,j)$ with $\pi_r\Phi_y M(j)\ne0$. In
Section~\ref{sec:sim} we take $a=B/t$ with $B>0$ fixed, so that the factor
$e^{-taj}=e^{-Bj}$ in the sum over $j$ is independent of $t$.

\begin{theorem}\label{th:detection}
Let $M$ be a faithful $C_2$-cofinite irreducible ordinary
$g$-twisted $V$-module, where $g$ has finite order.
Choose $D\in\Z_{\ge0}$ with $V_d=0$ for $d<-D$ and fix $b$
as in \eqref{b}.
For $0\ne y\in V$ let $n(y)$ be the largest weight of a
nonzero homogeneous component of $y$. Then
\[
 D_a(y):=\min_{\substack{r,j\in\ell^{-1}\Z_{\ge0}\\ \pi_r\Phi_y M(j)\ne0}}
                 (r+aj)\le n(y)+D+ab\qquad(a\ge0).
\]
In particular, for $u\in\mathbb R$ and $a>0$,
\begin{equation}\label{test}
   \dim V_{\le u}\le
      \sum_{j\in\ell^{-1}\Z_{\ge0}}\dim M(j)\,\dim M_{\le u+D+a(b-j)} .
\end{equation}
\end{theorem}
\begin{proof}
We count zeros of two polynomial maps in $v$ obtained from
\eqref{eq:poly}. The usual bound on the number of zeros applies
by considering a nonzero coordinate of each map.
The first count produces a nonzero state of lower weight.
The bound for that state gives more zeros than the degree of
the second polynomial permits.

Suppose the bound fails and choose a counterexample $(y,a_*)$
with $n(y)$ minimal. Put $F(a)=D_a(y)-ab$. By Lemma~\ref{lem:zero},
$\pi_0\Phi_y M(J)\ne0$ for some $J$. Thus $F(0)=0$ and $F$ is
continuous on $[0,a_*]$, since $D_a(y)\le aJ$ and only $j\le J$,
$r\le a_*J$ need be considered.

Since $n(y)+D\ge0$, we can choose $0<a<a_*$ with
$n(y)+D<F(a)<F(a_*)$. For any pair $r,j$
attaining the minimum $D_a(y)$ we have $j>b$, since otherwise the same
pair would give $F(a_*)\le F(a)$. By \eqref{b} choose $o_q(x)$ with
$q>p(x)$ and $u\in M(j-q)$ such that $\pi_r\Phi_y o_q(x)u\ne0$.
Put $d=\wt x$.

Consider the $M(r)$-valued polynomial $\pi_r[o_v(x),\Phi_y]u$. The first
product involves the pair $(r-v,j-q)$, the second the pair
$(r,j-q+v)$. Their respective values of the weighted sum are
$D_a(y)-v-aq$ and $D_a(y)+a(v-q)$. By the definition of $D_a(y)$,
the first product vanishes for $v>-aq$ and the second for $v<q$. At $v=q$ only
the second product survives. Thus the polynomial is nonzero,
but it vanishes at every allowed degree in $(-aq,q)$. These
degrees have spacing one, so there are at least $(1+a)q-1$ zeros.
By \eqref{eq:poly} there is a largest $i\ge0$ with $x_i y\ne0$,
and the polynomial has degree at most $i$. Since $q>p(x)\ge d$,
\[
       i+1\ge(1+a)q,\qquad
       \gamma:=i+1-d\ge aq+(q-d)>aq .
\]

As $n(x_i y)\le n(y)-\gamma<n(y)$, the bound holds for $x_i y$.
Choose $r',j'$ with $\pi_{r'}\Phi_{x_i y} M(j')\ne0$~and
\[
             r'+aj'\le n(y)-\gamma+D+ab<D_a(y)-\gamma .
\]
The second polynomial $\pi_{r'}[o_v(x),\Phi_y]|_{M(j')}$ takes
values in $\Hom_\C(M(j'),M(r'))$ and has degree exactly $i$
in $v$. Indeed, its leading coefficient is
$(-1)^i\pi_{r'}\Phi_{x_i y}|_{M(j')}/i!\ne0$.
For $-\gamma<v\le d$ both products vanish, since
\[
          r'-v+aj'<D_a(y),\qquad r'+a(j'+v)<D_a(y)-\gamma+ad<D_a(y) .
\]
This half-open interval has length $\gamma+d=i+1$ and hence
contains exactly $i+1$ points of the same coset, a contradiction.

Consequently the components $\pi_r\Phi_y|_{M(j)}$ with
$r+aj\le u+D+ab$ determine $y\in V_{\le u}$. For $a>0$ only
finitely many pairs $(r,j)$ satisfy this inequality. Grouping
the components by $j$ gives an injection
\[
 V_{\le u}\ \longrightarrow\
 \bigoplus_{j\in\ell^{-1}\Z_{\ge0}}
      \Hom_\C\bigl(M(j),M_{\le u+D+a(b-j)}\bigr).
\]
Taking dimensions gives \eqref{test}.
\end{proof}

\section{A uniform lower bound for the degrees of the spanning modes}\label{sec:margin}

By \eqref{b}, modes of degree $e>p(x)$ suffice to span $M(r)$
for $r>b$. Discreteness gives $e-p(x)\ge1/(2\ell)$ for these
modes. For the dimension estimates we need a lower bound on
$e-p(x)$ proportional to $p(x)$, even for arbitrarily large
$\wt x$.

\Needspace{6\baselineskip}
\begin{proposition}\label{cut}
Let $M$ be a $C_2$-cofinite irreducible ordinary $g$-twisted
$V$-module, where $g$ has finite order. With $p(x)$ as in
\eqref{eq:Uc}, there exist $b\in\ell^{-1}\Z_{\ge0}$ and $c>1$ such that
\begin{equation}\label{L}
         M(r)=\sum_{x,\,e>c p(x)}o_e(x)M(r-e)\qquad(r>b).
\end{equation}
\end{proposition}

Suppose the proposition fails. We use a filtration to construct
functionals on successively higher weight spaces for which the
optimal constants tend to one. For each input degree we compare
the least weight detected by such a functional with a reference
weight. The resulting differences admit affine upper bounds of
slope one. Interpolation will let us decrease the slope until
we obtain a constant bound, which Lemma~\ref{finite} rules out.

\subsection{The filtration}
For a word $X=x^1_{n_1}\cdots x^k_{n_k}$ set $p(X)=\sum_i p(x^i)$.
For $c\ge1$ define an increasing filtration by
\[
 F^c_qM=\Span\{Xu:u\in M(t),\ t+c p(X)\le q\},\qquad
 F^c_{<q}M=\bigcup_{v<q} F^c_v M.
\]
Each filtration subspace is graded by weight. We call $t+c p(X)$
the \emph{filtration degree} of the expression $Xu$. The empty word gives
$M(r)\subseteq F^c_r M$. Since $p(XY)=p(X)+p(Y)$, we have
$X F^c_{<t}M\subseteq F^c_{<t+c p(X)}M$.
Absorbing the rightmost mode $o_e(x)$ into the input changes
the filtration degree by $e-cp(x)$, so the degree decreases if $e<cp(x)$.

The next lemma explains the role of $c>1$ in Proposition~\ref{cut}.
Modulo terms of lower filtration degree, it expresses $Xu$ as a sum
of vectors $y_nu$ with $n+1\le -(c-1)p(X)$. In Section~\ref{sec:sim}
this gives the factor $e^{-t(c-1)k}$ in \eqref{eq:saving} for words
with $p(X)\ge k$. Taking $k=R/t$ gives $e^{-(c-1)R}$,
which tends to zero as $R\to\infty$ independently of $t$.

\Needspace{11\baselineskip}
\begin{lemma}\label{save}
If $u\in M(t)$, $Xu\in M(r)$ and $q=t+c p(X)$, then
\begin{equation}\label{savebound}
 Xu\in\Span\{o_{r-t}(y)u:\wt y\le r-t-(c-1)p(X)\}
                                       +F^c_{<q}M.
\end{equation}
If the class of $Xu$ in $F^c_q M/F^c_{<q}M$ is nonzero, then
$u\notin F^c_{<t}M$ and every mode $o_e(x)$ in $X$ satisfies
$e\ge c p(x)$. Moreover,
\begin{equation}\label{eq:proper}
           M(r)\cap F^c_{<r}M=\sum_{x,\,e>c p(x)}o_e(x)M(r-e).
\end{equation}
\end{lemma}
\begin{proof}
Apply Lemma~\ref{single} with $a_i=cp(x^i)$. Each remainder
has a rightmost factor that can be absorbed into the input to
lower the filtration degree. For the single modes, the bound
in \eqref{singlebound} becomes
\[
 r-t+\sum_i\bigl(\wt x^i-cp(x^i)\bigr)
             \le r-t-(c-1)p(X).
\]
This proves \eqref{savebound}.

The modes commute modulo terms of lower filtration degree, since
$p(x_i y)<p(x)+p(y)$ for $i\ge0$ whenever $x_i y\ne0$.
Thus any mode of $X$ may be moved to the right. Replacing $u$
by an expression of filtration degree below $t$ also lowers $q$.
This proves the second assertion.

Finally, take $Xu\in M(r)$ with $q=t+cp(X)<r$. The word is
nonempty, and its mode degrees sum to $r-t>cp(X)$, so some
factor has $e>cp(x)$. Move it to the left. All commutator
terms are shorter words of filtration degree less than $r$.
Induction on length, starting with one mode, gives the inclusion
from left to right in \eqref{eq:proper}. Conversely, for
$e>cp(x)$ and $v\in M(r-e)$ the expression $o_e(x)v$ has
filtration degree $r-e+cp(x)<r$.
\end{proof}

\subsection{The least weight detected by a functional}
Choose $b\in\ell^{-1}\Z_{\ge0}$ with $b\ge1$ so that \eqref{b} and
Lemma~\ref{finite} hold for $r>b$. For each $r>b$ with $M(r)\ne0$
let $c(r)$ be the largest $c$ for which
\[
              M(r)=\sum_{x,\,e\ge c p(x)}o_e(x)M(r-e) .
\]
Here we use $e\ge c p(x)$ to include the endpoint. Indeed,
$1<e/p(x)$ and $e\le r$ imply $p(x)<r$. Since $e$ and $p(x)$
lie in discrete sets, only finitely many such ratios occur.
Thus $c(r)$ exists and exceeds one by \eqref{b}.

If the infimum of $c(r)$ over nonzero $M(r)$ with $r>b$
exceeds one, any $c$ strictly between one and this infimum
gives \eqref{L}. Assume that Proposition~\ref{cut} fails.
Then the infimum is one. Let $H_1$ be the first $r>b$ with
$M(r)\ne0$ and $H_{i+1}$ the first such degree after $H_i$
with $c(H_{i+1})<c(H_i)$. Thus $H_i\to\infty$
and $c(H_i)\downarrow1$. The modes with $e>c(H_i)p(x)$ do
not span $M(H_i)$, since otherwise a larger constant would work.
By \eqref{eq:proper} we can choose $0\ne\eta_i\in M(H_i)^*$
such that $\eta_i F^{c(H_i)}_{<H_i}M=0$.
By the definition of $c(H_i)$ the modes with $e\ge c(H_i)p(x)$
suffice to span $M(H_i)$. As $\eta_i$ vanishes on the images
for $e>c(H_i)p(x)$, some mode
$o_{e_i}(x^{(i)})$ with $e_i=c(H_i)p(x^{(i)})$ satisfies
$\eta_i o_{e_i}(x^{(i)})\ne0$. Its input degree $t_i=H_i-e_i$
is at most $b$. Indeed, $c(t)>c(H_i)$ whenever $b<t<H_i$ and
$M(t)\ne0$. Hence \eqref{eq:proper} gives
$M(t)\subseteq F^{c(H_i)}_{<t}M$ for $b<t<H_i$,
so an input of any such degree would give an output in
$F^{c(H_i)}_{<H_i}M$. Consequently the numbers
\begin{equation}\label{eq:N}
 N_i=t_i+p(x^{(i)})\in(2\ell)^{-1}\Z
 \quad\text{satisfy}\quad
 N_i-\frac{H_i}{c(H_i)}=\left(1-\frac{1}{c(H_i)}\right)t_i\longrightarrow0 .
\end{equation}

For the rest of this section $W$ denotes a word. Let $\mathcal W$
be the set of words $W$ in modes of positive degree for which
$\eta_i W\ne0$ for infinitely many $i$. In particular, the empty
word belongs to $\mathcal W$.

For $W\in\mathcal W$, the functional $\eta_i W$ is supported on
$M(H_i-\deg W)$. Whenever $\eta_i W\ne0$, we therefore have
$H_i-\deg W+c(H_i)p(W)\ge H_i$. Letting $i$ tend to infinity
along these indices gives
\begin{equation}\label{nu}
                       \deg W\le p(W)\qquad(W\in\mathcal W).
\end{equation}
Every $W\in\mathcal W$ extends to a word $Wo_e(x)\in\mathcal W$.
Indeed, for large $i$ with $\eta_i W\ne0$ we have $H_i-\deg W>b$.
Lemma~\ref{finite} gives $\eta_i W o_e(x)\ne0$ for some $x\in\cF$
and $e>0$. Since
\[
 \deg W+e\le c(H_i)\bigl(p(W)+p(x)\bigr)
        \le c(H_1)\bigl(p(W)+p(x)\bigr)
\]
and $\cF$ is finite, only finitely many pairs $(x,e)$ are
possible. One occurs infinitely often.

For fixed $t\in\ell^{-1}\Z_{\ge0}$ we compare the least weight of a state
$y$ for which $\eta_i W\Phi_y M(t)\ne0$ with $N_i-\deg W$. By
\eqref{eq:N}, this reference weight differs from $H_i/c(H_i)-\deg W$
by $o(1)$ and lies in the fixed lattice $(2\ell)^{-1}\Z$.~Put
\[
 \begin{aligned}
 h_{W,i}(t)&=N_i-\deg W-\min\{\wt y:\eta_i W\Phi_y M(t)\ne0\},\\
 h_W(t)&=\limsup_{i\to\infty}h_{W,i}(t),
 \end{aligned}
\]
where $y$ ranges over homogeneous eigenvectors and an empty
minimum gives $h_{W,i}(t)=-\infty$. The larger $h_{W,i}(t)$ is,
the smaller the weight needed to detect $\eta_i W$ on $M(t)$.
Appending a mode of degree $s$ to $W$ subtracts $s$ from the
reference weight $N_i-\deg W$.

\begin{lemma}\label{lem:bounds}
For every $W\in\mathcal W$,
\begin{equation}\label{anchor}
  h_W(t)\le t+p(W)-\deg W\quad(t\in\ell^{-1}\Z_{\ge0}),\qquad
  h_W(t)\ge t\quad\text{for some }t\le b .
\end{equation}
\end{lemma}
\begin{proof}
Nonvanishing requires $t+c(H_i)(p(W)+p(y))\ge H_i$.
For fixed $t$ this forces $p(y)=\wt y$ for all large $i$. Thus
\[
       h_{W,i}(t)\le N_i-\frac{H_i}{c(H_i)}+\frac{t}{c(H_i)}+p(W)-\deg W ,
\]
which gives the upper bound by \eqref{eq:N}.

For each $i$ with $\eta_i W\ne0$, choose a word $X$ and $u\in M(t)$
with $\eta_i WXu\ne0$ minimizing $q=t+c(H_i)p(X)$. For fixed $i$
there are only finitely many such values of $q$ in a bounded
interval, since $t,p(X)\in(2\ell)^{-1}\Z_{\ge0}$. We have
$H_i-c(H_i)p(W)\le q\le H_i-\deg W$,
where the lower bound follows from $\eta_i WXu\ne0$ and the
upper bound from the empty word. If $W$ is nonempty, then
$t\le q\le H_i-\deg W<H_i$. Minimality gives
$u\notin F^{c(H_i)}_{<t}M$, so $t\le b$ by the choice of $H_i$
and \eqref{eq:proper}. If $W$ is empty, the mode of degree
$e_i$ chosen above attains the minimum $H_i$ with $t_i\le b$.

By minimality $\eta_i W$ kills the remainder in \eqref{savebound}.
Hence $\eta_i W\Phi_y u\ne0$ for some $y$ with
\[
 \begin{aligned}
 \wt y&\le H_i-\deg W-t-(c(H_i)-1)p(X)\\
      &\le \frac{H_i}{c(H_i)}-\deg W-\frac{t}{c(H_i)}+(c(H_i)-1)p(W).
 \end{aligned}
\]
Only finitely many $t\in\ell^{-1}\Z_{\ge0}$ satisfy $t\le b$. On an infinite
subsequence with $t$ fixed, the last inequality~gives
\[
 h_{W,i}(t)\ge N_i-\frac{H_i}{c(H_i)}+\frac{t}{c(H_i)}-(c(H_i)-1)p(W).
\]
Now \eqref{eq:N} and $c(H_i)\to1$ give $h_W(t)\ge t$.
\end{proof}

\subsection{Interpolation}
The choice of $N_i$ in \eqref{eq:N} ensures that all finite
values of $h_{W,i}$ belong to $(2\ell)^{-1}\Z$. Consequently, if
$h_W(t)$ is finite, then $h_{W,i}(t)\le h_W(t)$ for all
sufficiently large $i$, with equality for infinitely many $i$.

Fix $W\in\mathcal W$ and a homogeneous eigenvector $x$ of weight
$d$. Let $s=s_W(x)$ be the largest positive mode degree with
$Wo_s(x)\in\mathcal W$, or zero if there is none. It is finite
by \eqref{nu}. For each fixed allowed $v>s$, the word
$Wo_v(x)$ is outside $\mathcal W$. Thus there exists $i_0(v)$
such that $\eta_i W o_v(x)=0$ for all $i\ge i_0(v)$.
In the next lemma we first restrict $v$ to a finite set and
then use this vanishing to estimate $h_W$ at a larger input
degree.

\Needspace{12\baselineskip}
\begin{lemma}\label{lem:step}
With $W,x,d$ and $s=s_W(x)$ as above, fix $t\in\ell^{-1}\Z_{\ge0}$ and an
allowed degree $q$ for $x$.
Suppose that along an infinite subsequence there are $u_i\in M(t)$
and homogeneous eigenvectors $y_i$ such that $z=N_i-\deg W-\wt y_i$
is constant and the polynomials $f_i(v)=\eta_i W[o_v(x),\Phi_{y_i}]u_i$
satisfy $f_i(q)\ne0$. Then for some allowed $v>s$,
\begin{equation}\label{first}
            h_W(t+v)\ge z,\qquad v\le s+d+h_W(t)-z .
\end{equation}
If $q>s$, we can take $v\le q$.
\end{lemma}
\begin{proof}
For each $j\ge0$ with $\eta_i W\Phi_{x_j y_i}u_i\ne0$ we have
\[
             z+j+1-d=N_i-\deg W-\wt(x_j y_i)\le h_{W,i}(t).
\]
Such a $j$ exists for each $i$ in the subsequence, by
\eqref{eq:poly}. Thus $h_W(t)\ge z+1-d$ and it is finite by
\eqref{anchor}. Discarding finitely many $i$, we obtain the
uniform bound $\deg_v f_i\le D_0:=\floor{d-1+h_W(t)-z}$.

For each remaining $i$, let $v_i$ be the first allowed degree
above $s$ for which $f_i(v_i)\ne0$. A nonzero polynomial of
degree at most $D_0$ cannot vanish at the first $D_0+1$ such
degrees. These degrees have spacing one, so
$v_i\le s+D_0+1\le s+d+h_W(t)-z$. If $q>s$, then $v_i\le q$
as well.

The $D_0+1$ candidate degrees depend only on $x,s,D_0$. Pass
to an infinite subsequence on which $v_i=v$ is constant.
For this fixed $v>s$ and all $i\ge i_0(v)$ in the subsequence
we have $\eta_i W o_v(x)=0$. Hence
$0\ne f_i(v)=-\eta_i W\Phi_{y_i}o_v(x)u_i$.
As $o_v(x)u_i\in M(t+v)$, this gives $h_{W,i}(t+v)\ge z$.
Taking the upper limit proves \eqref{first}.
\end{proof}

\subsection{Decreasing the slope}
\begin{proof}[Conclusion of the proof of Proposition~\ref{cut}]
Suppose some $h_W$ has an affine upper bound of rational slope
$a\in[0,1]$. We will show that $a>0$ and that, possibly
after changing $W$, we obtain such a bound of slope
$\max\{0,a-1/(2\ell b)\}$.
We may start with $a=1$ by Lemma~\ref{lem:bounds}.

For each $Y\in\mathcal W$ put
$\lambda_Y=\sup_{t\in\ell^{-1}\Z_{\ge0}}(h_Y(t)-at)$. By \eqref{anchor},
$\lambda_Y\ge0$, and by hypothesis at least one $\lambda_Y$ is
finite. Write $a=m/n$ with $m,n\in\Z$ and $n>0$. The finite values of
$h_Y(t)-at$ lie in $(2\ell n)^{-1}\Z$, independently of $Y$.
Thus every finite supremum is attained, and among these suprema
there is a least one. Choose $W$ attaining it and put
\[
       \lambda=\lambda_W,\qquad \Delta(t)=\lambda+at-h_W(t).
\]
We put $\Delta(t)=+\infty$ when $h_W(t)=-\infty$.
If $a=1$, we choose the empty word, whose intercept is zero by
\eqref{anchor}. We first apply Lemma~\ref{lem:step} to bound
$s_W(x)$ for each $x$. A second application uses this bound
to show that $\Delta(r)$ grows at least linearly for $r>b$,
allowing us to decrease the slope.

\smallskip
\noindent\emph{First application of interpolation.}
For $x$ of weight $d$ we claim that $s=s_W(x)$ satisfies
\begin{equation}\label{forward}
                 s+\Delta(u)\le a\min\{p(x),u\}
                                \quad\text{for some }u\in\ell^{-1}\Z_{\ge0} .
\end{equation}
If $s=0$, take $u$ with $\Delta(u)=0$. Otherwise $Wo_s(x)$
belongs to $\mathcal W$. By minimality of $\lambda$, there is a
$t$ with $h_{Wo_s(x)}(t)\ge\lambda+at$. Indeed, a finite
supremum is attained, and an infinite one allows a strict
inequality. By \eqref{anchor} the value at this $t$ is finite.
Discreteness now gives infinitely many $i$ for which we can
choose $u_i\in M(t)$ and $y_i$ with
\[
   \eta_i W o_s(x)\Phi_{y_i}u_i\ne0,\qquad
   z=N_i-\deg W-\wt y_i=s+h_{Wo_s(x)}(t)\ge s+\lambda+at .
\]
If $\eta_i W\Phi_{y_i}o_s(x)u_i\ne0$ infinitely often along this
subsequence, then $h_W(t+s)\ge z$. Since
$h_W(t+s)\le\lambda+a(t+s)$, we have $s\le as$, forcing $a=1$. In this case
$W$ is empty, so $s\le p(x)$ by \eqref{nu}. Put $v=s$.
Otherwise the commutator is nonzero at $q=s$ for infinitely many
$i$. Lemma~\ref{lem:step} gives $h_W(t+v)\ge z$ for some
$v\le s+d+h_W(t)-z\le d$. In either case, put $u=t+v$. Then
\[
      s+\Delta(u)\le s+\lambda+a(t+v)-z\le av,
      \qquad v\le\min\{p(x),u\},
\]
which proves \eqref{forward}.
Since $W$ has an extension in $\mathcal W$, there is an $x$ with
$s_W(x)>0$. For this $x$, \eqref{forward} and $\Delta(u)\ge0$
imply $a>0$.

\smallskip
\noindent\emph{Second application of interpolation.}
Put $\delta=\min\{a,1/(2\ell b)\}$. We prove
\[
                       \Delta(r)\ge\delta(r-b)
\]
by induction on the finite values of $\Delta$, which lie in
$(2\ell n)^{-1}\Z_{\ge0}$. We induct on $\Delta(r)$ because
the degree $u$ in \eqref{forward} need not be smaller than $r$.
The bound holds for $r\le b$ or $\Delta(r)=\infty$.
Let $r>b$ with $\Delta(r)$ finite. In each of the two cases below,
the resulting inequality also rules out $\Delta(r)=0$.

For infinitely many $i$ choose $y_i$ with
$N_i-\deg W-\wt y_i=h_W(r)$ and $\eta_i W\Phi_{y_i}M(r)\ne0$.
Expand a fixed basis of $M(r)$ using \eqref{b}. Only finitely
many modes occur in these expansions. Passing to a subsequence,
we can therefore fix $o_q(x)$ with $q>p(x)$ and take
$u_i\in M(r-q)$ such that $\eta_i W\Phi_{y_i}o_q(x)u_i\ne0$.

Write $s=s_W(x)$ and $d=\wt x$. By \eqref{forward} we have
$s\le ap(x)\le p(x)<q$. Since $x$ and $q$ are now fixed,
$\eta_i W o_q(x)=0$ for all sufficiently large $i$. The commutator
is therefore nonzero at $q$. Lemma~\ref{lem:step} with $t=r-q$
and $z=h_W(r)$ gives $s<v\le q$ and $h_W(r-q+v)\ge h_W(r)$.

If $v<q$, then $\Delta(r)\ge\Delta(r-q+v)+a(q-v)$.
Since $a(q-v)>0$, induction applies to $\Delta(r-q+v)$ and gives
\[
 \Delta(r)\ge\delta(r-q+v-b)+\delta(q-v)=\delta(r-b).
\]
If $v=q$, the second inequality of \eqref{first} gives
$q\le s+d+h_W(r-q)-h_W(r)$. Substituting the definition of
$\Delta$ and using $d\le p(x)$ and \eqref{forward} for the
corresponding $u$, we obtain
\[
 \begin{aligned}
 \Delta(r)&\ge\Delta(r-q)+aq+q-d-s\\
          &\ge\Delta(r-q)+aq+q-p(x)-s\\
          &\ge\Delta(r-q)+\Delta(u)
             +a\big(q-\min\{p(x),u\}\big)+q-p(x).
 \end{aligned}
\]
Here $q-p(x)>0$, so $\Delta(r)>0$ and both values of $\Delta$
on the right are strictly smaller than $\Delta(r)$. The last
two terms sum to at least
$\delta(q-u)+\delta b$, since $a\ge\delta$ and
$q-p(x)\ge1/(2\ell)\ge\delta b$. Induction now gives
\[
 \Delta(r)\ge\delta(r-q-b)+\delta(u-b)+\delta(q-u)+\delta b
              =\delta(r-b).
\]
Thus $h_W(r)\le\lambda+\delta b+(a-\delta)r$ for all $r$.
The new slope is rational since $b\in\ell^{-1}\Z_{\ge0}$. At each
step we may choose a new minimizing word, but $b$ and $\ell$
remain fixed. Starting at $a=1$, we reach slope zero in
finitely many steps, contradicting the necessity of $a>0$.
\end{proof}

\section{Graded dimensions and the diagonal action}\label{sec:sim}

We construct a homogeneous basis of $M$ consisting of vectors
$Xu$. For some $R>0$ and all $0<t\le1$, the vectors with
$p(X)<R/t$ will contribute at least half of the graded dimension
at $e^{-t}$. We use these vectors to bound the number of copies
of $M$ in the diagonal action.

\subsection{Two counting lemmas}
For a locally finite multiset $\mathcal D$ of real numbers
bounded below, $t>0$ and $H\in\mathbb R$, put
\[
 Z_{\mathcal D}(t;H)=\sum_{\substack{r\in\mathcal D\\ r\le H}}e^{-tr},
 \qquad Z_{\mathcal D}(t)=\sum_{r\in\mathcal D}e^{-tr},
\]
counting multiplicities. For $M$ and $V$ we use, respectively,
the degrees $r$ and weights $d$, with multiplicities $\dim M(r)$
and $\dim V_d$. Recall that we have passed to the quotient by
the annihilator of $M$, so $Z_V$ here is $Z_A$ in the notation
of the introduction. For a set of homogeneous basis vectors we use
the multiset of their degrees. We work with the truncated sums
until we have proved convergence.

\begin{lemma}\label{lem:ordered}
Let $X,Y$ be two such multisets and $L\in\mathbb R$. If
\[
 \#\{x\in X:x\le u\}\le\#\{y\in Y:y\le u+L\}
                    \qquad(u\in\mathbb R),
\]
then for all $t>0$ and $H\in\mathbb R$,
\begin{equation}\label{eq:ordered}
                    Z_X(t;H)\le e^{tL}Z_Y(t;H+L).
\end{equation}
\end{lemma}
\begin{proof}
List both multisets in nondecreasing order. Then $y_i\le x_i+L$.
Sum $e^{-t x_i}\le e^{tL}e^{-t y_i}$ over $x_i\le H$.
\end{proof}

\begin{lemma}\label{lem:indices}
Let $w$ be a vector in a weak $g$-twisted $V$-module and
$u,L\in\mathbb R$. The span of the vectors $y_n w$ with
$\deg y_n\le u$ and $n+1\le L$ has dimension at most
$2\dim V_{\le u+L}$. If $L\le0$, the bound
is $\dim V_{\le u+L}$.
\end{lemma}
\begin{proof}
Use $(Ty)_{n+1}=-(n+1)y_n$ to raise $n$ in its coset of $\Z$
to the largest index with $n+1\le L$. Stop at $-1$ if it is
reached first, to avoid division by zero. This leaves at most
two indices for each eigenspace of $g$, and only one if $L\le0$.
The mode degree is unchanged, so every resulting state has
weight at most $u+L$. Summing over the eigenspaces gives the bound.
\end{proof}

\subsection{The contribution of words with large \texorpdfstring{$p(X)$}{p(X)}}
Fix $b,c$ as in Proposition~\ref{cut}, enlarging $b$ so that
\eqref{b} holds. By Lemma~\ref{finite}
there exists $B>0$ with $Z_M(B)<\infty$. Fix $0<t\le1$ and
take $a=B/t$ in Theorem~\ref{th:detection}. The right side of
\eqref{test} counts the numbers $r+aj\le u+D+ab$ with
multiplicities $\dim M(r)\dim M(j)$. Applying \eqref{eq:ordered}
to the weights of $V$ and the multiset of all $r+aj$ gives
\[
 \begin{aligned}
 Z_V(t;H)
 &\le e^{tD+Bb}
       \sum_{\substack{r,j\in\ell^{-1}\Z_{\ge0}\\ r+aj\le H+D+ab}}
       \dim M(r)\dim M(j)\,e^{-tr}e^{-Bj}\\
 &\le e^{D+Bb} Z_M(t;H+D+ab)Z_M(B).
 \end{aligned}
\]
Here $aj\ge0$ gives $r\le H+D+ab$, and the sum over $j$ is
bounded by the convergent series at $B$. Thus
\begin{equation}\label{eq:record}
      Z_V(t;H)\le C Z_M(t;H+D+Bb/t),\qquad C=e^{D+Bb}Z_M(B).
\end{equation}

Fix a homogeneous basis of $M$ and a homogeneous eigenbasis
of $V$. In each $F^c_q M/F^c_{<q}M$ choose a basis represented by
vectors $Xu$ with $u\in M(t_0)$ and $t_0+c p(X)=q$.
We take $u$ and the states in $X$ from the fixed bases.
The representatives form a homogeneous basis of $M$, since
the filtration is exhaustive and its degrees are locally finite.
By Lemma~\ref{save} each mode of $X$ has positive degree and
$u\notin F^c_{<t_0} M$. Equations~\eqref{eq:proper} and~\eqref{L}
therefore give $t_0\le b$. For $k\ge0$ let $\mathcal B_k$
consist of those representatives with $p(X)\ge k$.

Put $L=(c-1)k$. By \eqref{savebound}, each $Xu\in\mathcal B_k$
of degree $r$ agrees modulo terms of lower filtration degree
with a sum of vectors $y_nu$ satisfying $\deg y_n=r-t_0$
and $n+1\le-L$.
Choose one such sum for each $Xu$. It represents the same class
as $Xu$ in the corresponding filtration quotient. The sums are
therefore linearly independent, since any nontrivial relation
among them would give one among the basis classes of highest
filtration degree occurring in the relation.
Since $t_0\ge0$, Lemma~\ref{lem:indices} applied to each
basis vector $u$ of $M_{\le b}$ gives
\[
 \#\{Xu\in\mathcal B_k:r\le H\}
        \le(\dim M_{\le b})\dim V_{\le H-L}.
\]
Apply Lemma~\ref{lem:ordered} with $\dim M_{\le b}$ copies of the
multiset of weights of $V$ and with $-L$ in place of $L$. We get
\begin{equation}\label{eq:saving}
       Z_{\mathcal B_k}(t;H)\le(\dim M_{\le b})e^{-tL}Z_V(t;H-L).
\end{equation}

Choose $R>0$ so that $(c-1)R>D+Bb$ and
$(\dim M_{\le b})Ce^{-(c-1)R}<1/2$. For $k=R/t$ put
$H'=H-(c-1)R/t+D+Bb/t$.
The choice of $R$ gives $H'\le H$ for $0<t\le1$. Thus
\eqref{eq:saving} and \eqref{eq:record} give, at every finite $H$,
\[
 \begin{aligned}
 Z_{\mathcal B_{R/t}}(t;H)
   &\le(\dim M_{\le b})e^{-(c-1)R} Z_V\bigl(t;H-(c-1)R/t\bigr)\\
   &\le(\dim M_{\le b})Ce^{-(c-1)R} Z_M(t;H')
    \le\tfrac12 Z_M(t;H).
 \end{aligned}
\]
Thus the vectors $Xu$ with $p(X)<R/t$ account for at least half
of every truncated sum. At this point the only infinite series
whose convergence we have used is $Z_M(B)$.

Fix $0<t\le1$. Since $p(x)\ge1/(2\ell)$, the words with
$p(X)<R/t$ have length at most $2\ell R/t$. The states
that occur belong to the fixed basis of $V$ and have weight
less than $R/t$, so there are only finitely many choices.
For each ordered list of these states, summing over the
positive mode degrees gives a product of convergent geometric
series. Since $u$ ranges over a basis of $M_{\le b}$, the contribution
of all these words is bounded independently of $H$ for fixed $t$.
It is at least $\tfrac12 Z_M(t;H)$, so $Z_M(t)$ converges.
Equation~\eqref{eq:record} gives convergence of $Z_V(t)$.
For $t>1$, compare the terms of nonnegative
degree or weight with those at $t=1$. There are only finitely
many terms of negative weight.

Letting $H\to\infty$ in \eqref{eq:record} and \eqref{eq:saving},
with $k=0$ in the latter, gives
\begin{equation}\label{eq:uniform}
          (\dim M_{\le b})^{-1} Z_M(t)\le Z_V(t)\le C Z_M(t)
                                       \qquad(0<t\le1).
\end{equation}
Moreover, the basis vectors $Xu$ with $p(X)<R/t$ contribute
at least half of $Z_M(t)$.

\subsection{The diagonal action}
We use the following elementary form of the density theorem.
\begin{lemma}\label{lem:diagonal}
If $w_1,\ldots,w_k$ are linearly independent vectors in an
irreducible ordinary $g$-twisted $V$-module $M$, then
$w=(w_1,\ldots,w_k)$ generates $M^{\oplus k}$ under the diagonal
action.
\end{lemma}
\begin{proof}
Every endomorphism of $M$ is scalar, since it has an eigenvector
on the finite-dimensional lowest weight space and this vector
generates $M$. The direct sum $M^{\oplus k}$ is semisimple.
If the submodule generated by $w$ were proper, projection onto
a simple summand of a complement would give a nonzero homomorphism
to $M$ vanishing on $w$. This would give a nontrivial linear
relation among the $w_i$.
\end{proof}

\begin{proof}[Proof of Proposition~\ref{prop:deep} and Theorem~\ref{th:main}]
Fix $\rho\ge1$. To bound the dimension of the space in
\eqref{eq:orthogonal}, consider any linearly independent family
of homogeneous vectors $w_i\in U_\rho(M')^\perp\cap M(b_i)$,
$1\le i\le k$.
In the $i$th copy of $M$ assign degree $r-b_i$ to $M(r)$.
The resulting grading is compatible with the mode degrees and
makes $w=(w_1,\ldots,w_k)$ homogeneous of degree zero.

By Lemma~\ref{lem:diagonal}, each vector of the fixed homogeneous
basis of $M_{\le b}$, placed in any one copy, is a linear combination
of vectors $Yw$. Projecting to the required degree, we may take
all words $Y$ in each expression to have that total degree.
Fix these finitely many expressions and let $J$ be the largest
value of $p(Y)$ among the words used. Thus $J$ may depend on
the tuple $w$ but is independent of $t$.

For $0<t\le1$ put $L_t=(1+\rho)(R/t+J)$. In each copy
select the basis vectors $Xu\in M(r)$ with
$p(X)<R/t$. In copy $i$ such a vector is a linear combination
of $XYw$ of degree $r-b_i$. For every state $x$ occurring in
$XY$, \eqref{eq:orthogonal} gives $o_e(x)w=0$ for $e<-\rho p(x)$.
Apply Lemma~\ref{single} with the lower bounds $-\rho p(x)$.
Since $\wt x\le p(x)$ and $p(XY)=p(X)+p(Y)$, we obtain a
sum of vectors $y_mw$ with
\[
 \deg y_m=r-b_i,\qquad
 m+1=\wt y-(r-b_i)\le(1+\rho)p(XY)\le L_t.
\]
The same state $y$ acts on the entire tuple. Thus
Lemma~\ref{lem:indices} bounds the dimension of the span of
all selected vectors of degree at most $H$ by
$2\dim V_{\le H+L_t}$, with no multiplicative factor $k$.

These vectors are linearly independent. In copy $i$ the new
grading multiplies each contribution to the graded dimension
by $e^{tb_i}$, so the selected vectors contribute at least
$\tfrac12 e^{tb_i}Z_M(t)$. Apply Lemma~\ref{lem:ordered} to
the degrees of the selected vectors in the new grading and
two copies of the multiset of weights of $V$. Letting
$H\to\infty$ and using \eqref{eq:uniform}, we obtain
\[
 \frac{k}{2}Z_M(t)
   \le \frac12\sum_{i=1}^k e^{tb_i}Z_M(t)
   \le 2e^{tL_t} Z_V(t)
   \le 2C e^{(1+\rho)(R+tJ)} Z_M(t).
\]
The constants $C$ and $R$ are independent of $k$ and of the
tuple. Cancel $Z_M(t)>0$ and let $t\downarrow0$ with the tuple
fixed, so that $tJ\to0$. Since $U_\rho(M')^\perp$ has a homogeneous
basis, the resulting bound on $k$ gives
\[
                   \dim U_\rho(M')^\perp\le4C e^{(1+\rho)R}.
\]

By the duality noted after \eqref{eq:orthogonal}, $M'/U_\rho(M')$
is finite dimensional for every $\rho\ge1$. In particular $M'$
is $C_2$-cofinite. Interchanging
$M$ and $M'$ proves the assertion for $M$ as well, since
$M''\cong M$. The inclusions following Proposition~\ref{prop:deep}
now give Theorem~\ref{th:main}.
\end{proof}

\section{The minimal ideal and weak twisted modules}\label{sec:ideal}

Let $R$ be an irreducible weak $g$-twisted $V$-module and
$A=V/\operatorname{Ann}_V R$ as in Theorem~\ref{th:ideal}.
For $\textup{(a)}\Rightarrow\textup{(b)}$ we project the
action of $A$ to the lowest weight space of $R$. For
$\textup{(b)}\Rightarrow\textup{(c)}$ we construct the least
nonzero ideal of $A$ and adjoin the vacuum. Finally we prove
\textup{(a)} from \textup{(c)} by restriction to a $C_2$-cofinite
vertex subalgebra.

\Needspace{13\baselineskip}
\subsection{Products of fields on weak twisted modules}
To show that $Y(a,z)b\ne0$ for all nonzero $a,b\in A$, we need
a form of associativity valid for sums of $g$-eigenvectors.

\begin{lemma}\label{lem:translate}
Let $A$ be a vertex algebra and $Z$ a weak twisted $A$-module
for an automorphism of period $\ell$. Fix $p\ge1$ and
$a^1,\ldots,a^p\in A$. For each $i<j$, choose a common locality
exponent $L_{ij}\in\Z_{\ge0}$ on $A$ and $Z$ for all pairs of
eigencomponents of $a^i$ and $a^j$. For $W=A,Z$, put
\[
 \begin{aligned}
 H(\mathbf z)&=\prod_{i<j}(z_i-z_j)^{L_{ij}},\\
 F_W(\mathbf z)&=H(\mathbf z)Y_W(a^1,z_1)\cdots Y_W(a^p,z_p).
 \end{aligned}
\]
Then for $w\in Z$,
\begin{equation}\label{eq:groupmerge}
                F_Z(x+\mathbf u)w=Y_Z(F_A(\mathbf u)\vac,x)w ,
\end{equation}
in $Z((x^{1/\ell}))[[u_1,\ldots,u_p]]$, with powers of $x+u_i$
expanded in nonnegative powers of $u_i$.
\end{lemma}
\begin{proof}
The exponents $L_{ij}$ exist since each $a^i$ has only finitely
many eigencomponents. After multiplication by $H$, locality
allows us to place any one field last. Lower truncation on the
fixed vector $w$ thus gives simultaneous lower bounds on the
exponents. Only finitely many monomials have a given total
degree, so the substitution $z_i=x+u_i$ is defined coefficient
by coefficient. On the vacuum the creation property gives
$F_A(\mathbf u)\vac\in A[[\mathbf u]]$.

Fix one choice of eigencomponents of the $a^i$, denoted again by
$a^i$. Choose allowed indices $m_i$ such that $a^i_{m_i+j}w=0$
for $j\ge0$. These indices may depend on $w$ and on the
eigencomponents. With $\mathbf z^{\mathbf m}=\prod_i z_i^{m_i}$,
the series $\mathbf z^{\mathbf m}F_Z(\mathbf z)w$ has only
nonnegative integral powers of the $z_i$. For
$\mathbf b\in\Z_{\ge0}^p$, the Taylor coefficient of multi-index
$\mathbf b$ at $(x,\ldots,x)$ is
\[
 \operatorname{Res}_{z_1}\cdots\operatorname{Res}_{z_p}
      \prod_i(z_i-x)^{-b_i-1}\,\mathbf z^{\mathbf m}F_Z(\mathbf z)w ,
\]
with each kernel expanded in nonnegative powers of $x/z_i$.
Write $H(\mathbf z)=H(\mathbf z-x)=
\sum_{\mathbf k}h_{\mathbf k}\prod_i(z_i-x)^{k_i}$.
Expanding each factor $(z_i-x)^{k_i-b_i-1}$ in powers of
$x/z_i$, we find that the monomial indexed by $\mathbf k$
contributes
\[
       h_{\mathbf k}\prod_i\op_{r_i,m_i}(a^i,x)w,\qquad
                       r_i=m_i+k_i-b_i-1 ,
\]
in the order of the fields. Here we use the series $\op_{r,m}$
defined before \eqref{CT}, which requires no conformal vector.
Apply \eqref{CT} from right to left, starting with $Y_Z(\vac,x)w$.
The second sum vanishes at each step by the choice of the
$m_i$. The Taylor coefficient becomes
\[
 \sum_{\mathbf k,\mathbf j\ge0} h_{\mathbf k}
  \left(\prod_i\binom{m_i}{j_i}x^{m_i-j_i}\right)
  Y_Z\big(a^1_{k_1-b_1-1+j_1}\cdots a^p_{k_p-b_p-1+j_p}\vac,x\big)w .
\]
For each $\mathbf k$ the creation property bounds $j_p$, and lower
truncation bounds the remaining $j_i$ successively from right to left.
Thus the sum is finite. For fixed $\mathbf j$,
\[
 \sum_{\mathbf k}h_{\mathbf k}\,
 a^1_{k_1-b_1-1+j_1}\cdots a^p_{k_p-b_p-1+j_p}\vac
 =[\mathbf u^{\mathbf b-\mathbf j}]F_A(\mathbf u)\vac .
\]
This sum vanishes if any $j_i>b_i$, since $F_A(\mathbf u)\vac\in A[[\mathbf u]]$.
By the binomial theorem the Taylor coefficient is therefore
$[\mathbf u^{\mathbf b}]\prod_i(x+u_i)^{m_i}Y_Z(F_A(\mathbf u)\vac,x)w$.
Cancel the invertible scalar series $\prod_i(x+u_i)^{m_i}$
for this choice of eigencomponents. Since $H$ is independent
of this choice, summing over the eigencomponents gives
\eqref{eq:groupmerge}.
\end{proof}

\begin{lemma}\label{lem:domain}
If a vertex algebra $A$ admits a faithful irreducible weak twisted
module $R$ for an automorphism of finite order, then $Y(a,u)b\ne0$
for all nonzero $a,b\in A$. In particular any two nonzero ideals
have nonzero intersection, even if they are not invariant under
the automorphism.
\end{lemma}
\begin{proof}
Fix a common locality exponent $N$ as in Lemma~\ref{lem:translate}.
Taking $p=2$ and $u_2=0$ there gives, for every $w\in R$,
\[
 \left.(z_1-z)^N Y_R(a,z_1)Y_R(b,z)w\right|_{z_1=z+u}
                  =u^N Y_R(Y(a,u)b,z)w .
\]
The substitution is injective on series bounded below in both
variables. Indeed, the monomials of a fixed total degree $d$ become
$z^d(1+u/z)^\alpha$ for finitely many distinct $\alpha$. For
$m$ such exponents the matrix of the first $m$ coefficients is
$\bigl(\binom{\alpha}{j}\bigr)_{0\le j<m,\,\alpha}$, which is
invertible by the Vandermonde~determinant.

Suppose $a\ne0$ and $Y(a,u)b=0$. By injectivity we may undo the
substitution. Since $(z_1-z)^N$ is invertible in
$\C((z_1^{1/\ell}))((z^{1/\ell}))$, we obtain
$Y_R(a,z_1)Y_R(b,z)w=0$ for every $w\in R$.
The subspace $K_a=\{w\in R:Y_R(a,z)w=0\}$ is proper by
faithfulness. If $w\in K_a$ and $c\in A$, locality gives
$(z_1-z)^L Y_R(a,z_1)Y_R(c,z)w=0$ for large $L$. Canceling
in $R((z_1^{1/\ell}))((z^{1/\ell}))$ shows that every coefficient
of $Y_R(c,z)w$ lies in $K_a$. Thus $K_a=0$ by irreducibility.
All coefficients of $Y_R(b,z)w$ lie in $K_a$ for every $w$,
so $b=0$ by faithfulness.
If $a$ and $b$ belong to nonzero ideals $I$ and $J$, respectively,
all coefficients of $Y(a,u)b$ belong to $I\cap J$. This argument
requires no invariance of $I$ or $J$ under the automorphism.
\end{proof}

\Needspace{14\baselineskip}
\subsection{From the module to the contragredient of the adjoint module}
Assume \textup{(a)} and write $M=R$, viewed as a faithful
$g$-twisted $A$-module. Fix $\rho\ge1$ and consider
$U_\rho(A')^\perp\subseteq A$. Here we use the
untwisted action in \eqref{eq:Uc}, retaining $\ell$ as a period
so that $p(x)$ is the same as for $M$. The triangular argument
in \eqref{eq:orthogonal} uses only the contragredient formula and the
lower bound on weights. Applied to the adjoint module, it gives
$x_i v=0$ whenever $i+1>\wt x+\rho p(x)$, for every
$v\in U_\rho(A')^\perp$ and every homogeneous $g$-eigenvector $x\in A$.
For $e>0$, the operator $\pi_0\Phi_v o_e(x)=-\pi_0[o_e(x),\Phi_v]$
is polynomial in $e$ of degree at most $\wt x+\rho p(x)-1$
by \eqref{eq:poly}. A negative bound means that it is zero.

By Proposition~\ref{prop:deep} the graded quotient
$M/U_{\rho+1}(M)$ is finite dimensional. Choose $b$ such that
$M(j)\subseteq U_{\rho+1}(M)$ for $j>b$. This $b$ is independent
of $v$. We claim that
\[
 U_\rho(A')^\perp\longrightarrow\Hom_{\C}(M_{\le b},M(0)),
       \qquad v\longmapsto\pi_0\Phi_v|_{M_{\le b}}
\]
is injective. For $0\ne v\in U_\rho(A')^\perp$ let $j$ be least with
$\pi_0\Phi_v M(j)\ne0$, using Lemma~\ref{lem:zero}.
If $j>b$, choose a homogeneous eigenvector $x$, an allowed
degree $q>(\rho+1)p(x)$ and $u\in M(j-q)$ with
$\pi_0\Phi_v o_q(x)u\ne0$. For $e\in(q+\Z)\cap(0,q)$,
$o_e(x)u\in M(j-q+e)$, so $\pi_0\Phi_v o_e(x)u=0$ by minimality of $j$.
Thus the polynomial has at least $\#((q+\Z)\cap(0,q))=\lceil q\rceil-1\ge q-1$
zeros, but its degree is at most $\wt x+\rho p(x)-1<q-1$,
a contradiction.

The target of the injection is finite dimensional. Since
$U_\rho(A')^\perp$ is the restricted dual of $A'/U_\rho(A')$, the
quotient is finite dimensional as well. The inclusions proved
after Proposition~\ref{prop:deep} hold for any weak module.
In particular, $U_1(A')\subseteq C_1(A')$ and
$U_\rho(A')\subseteq C_j(A')$ for $j\ge2$ and
$\rho\ge1+2\ell(j-2)$. Thus $A'$ is $C_j$-cofinite for all
$j\ge1$. The case $j=2$ gives \textup{(b)}.

\subsection{The minimal ideal}
Assume now only \textup{(b)}. Proposition~\ref{prop:positive}
applied to the untwisted $A$-module $A'$ shows that
$U_1(A')^\perp$ is finite dimensional.
Here $A'$ need not be irreducible.

The lowest weight space of every nonzero ideal is killed by all
modes of negative degree, so it lies in $U_1(A')^\perp$
by \eqref{eq:orthogonal}. Choose a nonzero ideal $I$ minimizing
$\dim(I\cap U_1(A')^\perp)$. For any nonzero ideal $J$,
Lemma~\ref{lem:domain} gives $I\cap J\ne0$. By minimality,
\[
  0\ne I\cap U_1(A')^\perp
     =I\cap J\cap U_1(A')^\perp\subseteq J.
\]
Thus the intersection $S$ of all nonzero ideals is nonzero.
In particular, $S$ is an irreducible $A$-module, since
$A$-submodules of $A$ are ideals. Its construction makes $S$
invariant under every automorphism of $A$.

Restriction of functionals on each weight space gives a
surjective $A$-module map $A'\twoheadrightarrow S'$. Thus
\textup{(b)} implies that $S'$ is $C_2$-cofinite. Since $S$
is an irreducible ordinary $A$-module, Theorem~\ref{th:main}
gives $C_j$-cofiniteness of both
$S$ and $S'$ for all $j\ge1$.

\subsection{Adjoining the vacuum}
For $j\ge2$, write $C_j^A(S)=\Span\{a_{-j}s:a\in A,\ s\in S\}$
for the $C_j$-space of $S$ as an $A$-module. It has finite
codimension in $S$. To prove $C_2$-cofiniteness of the
vertex algebra $B=\C\vac+S$ we need to restrict the first input
as well. We will show that for some $N_0\ge2$,
\[
          C_{N_0}^A(S)\subseteq J:=\Span\{b_{-2}c:b,c\in S\}
                         \subseteq C_2(B).
\]
By translation $b_m c\in J$ for $m\le-2$, and \eqref{eq:comm}
gives $v_nJ\subseteq J$ for $v\in A$ and $n\le0$.

For each $a\in S$ we first find an integer $N(a)\ge2$ such that
\begin{equation}\label{eq:deepS}
               v_{-N}a\in J
                  \qquad(v\in A,\ N\ge N(a)).
\end{equation}
The span of the $b_m c$ with $b,c\in S$ is nonzero by
Lemma~\ref{lem:domain} and is a submodule by \eqref{eq:comm}.
It therefore equals $S$ by irreducibility. Fix $b,c$ and take $L\ge0$
such that $b_m c=0$ for $m>L$. For $m\le L$ and $N\ge2L+4$,
use \eqref{eq:bor} on $c$ with states $v,b$ and parameters
$(-N+L+2,m,-L-2)$ in place of $(m,n,j)$. The outer indices
of the iterates and of the reverse products are
$-N+L+2+m-i$ and $m-L-2-i$, respectively. Both are at most
$-2$, and both inputs belong to $S$. Hence
\[
              v_{-N}b_m c\equiv
             -\sum_{i\ge1}(-1)^i\binom{-L-2}{i}
                         v_{-N-i}b_{m+i}c\pmod J .
\]
For $m>L$ the assertion holds since $b_m c=0$. Each term on
the right has $m+i>m$ and $N+i\ge2L+4$, so descending induction
on $m$ works simultaneously for all $v\in A$ and $N\ge2L+4$.
For a finite sum of such products take the maximum of the
bounds. This proves \eqref{eq:deepS}.

By Proposition~\ref{prop:deep}, $U_1(S)$ has a finite-dimensional
graded complement in $S$. The modes defining $U_1(S)$ raise
weight, so induction from the lowest weight of $S$ shows that
the complement generates $S$ under these modes. Choose a basis of
the complement and take $N_0\ge2$ with $N_0\ge N(a)$ for every
basis vector $a$.

We induct on word length, starting with \eqref{eq:deepS} for
the empty word. For each generating mode $x_n$, $n<-1$, we have
\[
 v_{-N}x_n u=x_n v_{-N}u+
       \sum_{i\ge0}\binom{-N}{i}(v_i x)_{n-N-i}u.
\]
The first term belongs to $J$ by induction and $x_nJ\subseteq J$.
The remaining terms belong to $J$ by induction since
$n-N-i\le-N$. This proves $v_{-N}S\subseteq J$ for all $v\in A$
and $N\ge N_0$. In particular, $C_{N_0}^A(S)\subseteq J$, so
$\dim(S/J)<\infty$. Since $B=\C\vac+S$, this proves
\textup{(c)} with $I=S$.

\Needspace{14\baselineskip}
\subsection{Restriction to a vertex subalgebra}
The subalgebra in Theorem~\ref{th:ideal}\textup{(c)} inherits
a grading, though it need not contain the conformal vector of $A$.
We therefore give a spanning argument using only the grading.

\begin{lemma}[Strictly increasing mode indices]\label{lem:spanning}
Let $B$ be a $C_2$-cofinite vertex algebra graded by a discrete
subgroup of $\Q$, with weights bounded below. Let $s$ be a
grading-preserving automorphism of period $\ell$. There is a finite
set $X$ of homogeneous $s$-eigenvectors in $B$ such that for any
vector $w$ of a weak $s$-twisted $B$-module the submodule
generated by $w$ is spanned by
\[
          x^1_{n_1}\cdots x^a_{n_a}w,\qquad
              x^i\in X,\qquad n_1<\cdots<n_a<b ,
\]
including $w$ itself. Here $b$ may be any common bound with
$x_nw=0$ for $x\in X$ and $n\ge b$. The expansion of a word
preserves its total degree, with $\deg x_n=\wt x-n-1$.
\end{lemma}
\begin{proof}
We adapt \cite[Lemma~3.3]{Yam}. Choose an integer $K>0$ such
that $\wt x+K>0$ for every homogeneous $x\in B$. Put $N=K+2$.
By \cite[Proposition~4.4]{Li}, $B/C_N(B)$ is finite dimensional.
Since $C_N(B)$ is graded and $s$-stable, we can choose a set
$X$ of homogeneous $s$-eigenvectors representing a basis of
this quotient. For fixed $w$ we may take the maximum of the
truncation bounds for $x\in X$, since $X$ is finite. We induct
on the sum of $\wt x+K$ over the factors of a word. These sums
form a discrete set of nonnegative numbers, and the empty word
has sum zero.

First write each state as a linear combination of elements
of $X$ modulo $C_N(B)$.
To expand a mode of $u_{-N}v$, solve \eqref{eq:bor} with $j=-N$
for the term $i=0$ on the left. The two-mode terms decrease the
sum by $N-1-K=1$, and the remaining iterates decrease it by
$i\ge1$. Next order the indices by \eqref{eq:comm}. Each
commutator decreases the sum by at least $K+1$.

Finally, for equal adjacent indices use \eqref{eq:split}.
Each single mode decreases the sum by at least $K$. The other
terms replace $n,n$ by $n-i,n+i$ with $i>0$, up to ordering.
After reordering, discard terms that vanish by truncation.
At a fixed induction value each such replacement preserves the
length and the sum of the indices, and increases the sum of
their squares by $2i^2$. In a surviving ordered word the last
index is less than $b$. The fixed sum therefore bounds every
index from below as well. Since the indices lie in
$\ell^{-1}\Z$, there are only finitely many such tuples.
The process terminates, and all identities preserve total degree.
\end{proof}

Let $W$ be a weak $s$-twisted $B$-module and fix $w\in W$.
Enumerate the indices in $\ell^{-1}\Z$ below the truncation
bound $b$ of Lemma~\ref{lem:spanning} in decreasing order,
starting at $j=0$. Each index occurs at most once in a spanning
word. The mode at the $j$th position in this enumeration has
degree at least $j/\ell-C$, where $C$ depends only on $X$,
$\ell$ and $b$. Thus a word of length $a$ has total degree at
least $a(a-1)/(2\ell)-Ca$. In particular, the total degrees
are bounded below, and only finitely many spanning words have
any given total degree. Modulo $C_j^s$ for $j\ge2$, a nonempty
word can contribute only if $n_1\ge1-j$, leaving just finitely
many possibilities.

If $W$ is generated by a homogeneous vector of real degree $h$,
each position contributes either no mode or one mode with at
most $|X|$ choices of state. Consequently, for $0<t\le1$,
\begin{equation}\label{eq:spancount}
 \begin{aligned}
 Z_W(t):=\sum_r e^{-tr}\dim W(r)
    &\le e^{-th}\prod_{j\ge0}\big(1+|X|e^{t(C-j/\ell)}\big)\\
    &\le e^{C'/t}.
 \end{aligned}
\end{equation}
Indeed, the logarithm of the product is at most
$|X|e^{tC}/(1-e^{-t/\ell})=O(1/t)$. For a nonnegatively graded
module a mode of degree less than $-h$ kills every generator
of degree $h$. Hence the constants can be chosen uniformly for
all such generators of fixed degree.

\Needspace{8\baselineskip}
\begin{remark}[Right action on the graded dual]\label{rem:right}
Suppose that $W$ has a compatible grading bounded below.
The modes act on the right of the graded dual by precomposition.
For $f\in W(r)^*$ set $(f x_n)(w)=f(x_nw)$, so that
$f x_n\in W(r-\deg x_n)^*$. For fixed $x$ and $f$, the latter
space is zero for sufficiently negative $n$. Thus \eqref{eq:bor}
and \eqref{eq:split} give finite sums after composition on the
left with $f$. The argument of Lemma~\ref{lem:spanning} now shows
that the space generated by $f$ is spanned by
$f x^1_{n_1}\cdots x^a_{n_a}$ with $x^i\in X$, strictly increasing
indices and a common \emph{lower} bound on $n_1$.

Enumerating the allowed indices from this lower bound in increasing
order gives the same estimate, since $x_n$ now contributes
$-\deg x_n$ to the degree. For a word of length $a$, the change
in degree is bounded below by $a(a-1)/(2\ell)-Ca$ for a suitable
$C$. Only finitely many spanning words have any given total
degree.\remarkend
\end{remark}

\begin{proof}[Completion of the proof of Theorem~\ref{th:ideal}]
Assume \textup{(c)}. Replacing $I$ by $J=\sum_{i=0}^{\ell-1}g^i I$
makes the ideal $g$-stable. The vertex algebra $B=\C\vac+J$ is
still $C_2$-cofinite, since it is the sum of the finitely many
$C_2$-cofinite subalgebras $\C\vac+g^i I$ and $C_2(B)$ contains
each of their $C_2$-spaces.

If a $g$-stable ideal $J$ acts nontrivially on an irreducible
weak $g$-twisted module $R$, then
\begin{equation}\label{eq:Scyclic}
       R=\Span\{a_n w:a\in J,\ n\text{ allowed}\}
                         \qquad(0\ne w\in R).
\end{equation}
Indeed, the common kernel of the modes of $J$ is a proper
submodule by \eqref{eq:comm}, hence zero. Thus the span on the
right is nonzero. By Remark~\ref{rem:modes}\ref{rem:ideal} it is a submodule,
so it equals $R$ by irreducibility.

In our case $J$ acts nontrivially by faithfulness. We first
find an $L(0)$-eigenvector in $R$, which at this stage is only
a weak module. Fix $w\ne0$ and choose $a_n w\ne0$ in
\eqref{eq:Scyclic} with $a$ a homogeneous $g$-eigenvector.
The operator $L(0)=(\omega_A)_1$ comes from $A$ and has degree
zero, even though $\omega_A$ need not belong to $B$.
By Remark~\ref{rem:modes}\ref{rem:ideal}, each $L(0)^i a_n w$ is a linear
combination of vectors $y_m w$ with $y\in J$
and $\deg y_m=\deg a_n$. Since $J\subseteq B$, we can now apply
Lemma~\ref{lem:spanning} over $B$. Only finitely many spanning
words on $w$ have this total degree. This argument uses only the
degrees of the modes.

Thus the vectors $L(0)^i a_n w$, $i\ge0$, span a nonzero
finite-dimensional $L(0)$-invariant subspace. Choose an eigenvector
$u\ne0$ in it. By \eqref{eq:Scyclic} it generates $R$ over $B$.
Since $[L(0),x_n]=(\deg x_n)x_n$ on $R$, the spanning
vectors obtained from $u$ are $L(0)$-eigenvectors. Their
weights lie in a single coset of $\ell^{-1}\Z$, are bounded
below there and have finite multiplicities by the estimates
following Lemma~\ref{lem:spanning}.
Thus $R$ is ordinary as a twisted $A$-module. It is $C_2$-cofinite
over $B$, hence also over $A$. This proves \textup{(a)}.
The first two implications give the assertions about $S$, $S'$
and $A'$.
\end{proof}

\begin{corollary}\label{cor:finiteset}
Let $g$ be an automorphism of $V$ of finite order and $M$ a
$C_2$-cofinite irreducible ordinary $g$-twisted $V$-module.
There is a finite set $X$ of homogeneous $g$-eigenvectors of
positive weight in $V$ such that
\[
       \dim\bigg(W\bigg/\sum_{x\in X,\ n<1-j} x_n W\bigg)<\infty
                       \qquad(W=M,M',\quad j\ge1).
\]
\end{corollary}
\Needspace{8\baselineskip}
\begin{proof}
Put $A=V/\operatorname{Ann}_V M$. By Theorem~\ref{th:ideal},
$A$ has a least nonzero ideal $S$ and $\C\vac+S$ is $C_2$-cofinite.
Both $M$ and $M'$ are faithful over $A$, so each is cyclic over
$\C\vac+S$ by \eqref{eq:Scyclic}. Lift the representatives of
Lemma~\ref{lem:spanning} to homogeneous eigenvectors in $V$.
Since $g$ and $g^{-1}$ have the same eigenvectors, we may use
the same representatives for both twists. For each $j\ge1$
only finitely many spanning words have first index at least
$1-j$.

To arrange positive weights replace each lift $x$ by $T^m x$
for a common sufficiently large $m$ and omit zero vectors.
For $n<1-j$ we have $(T^m x)_n=(-1)^m n(n-1)\cdots(n-m+1)x_{n-m}$.
Since $n<0$, the scalar is nonzero. Thus the original bound
for $j+m$ gives the required one for $j$, with the same set of
states for all $j$.
\end{proof}

\subsection{Finitely generated weak modules for the inverse twist}\label{sec:inverse}
Let $s$ be an automorphism of finite order $\ell$. Recall that $V$
is $s$-regular if every weak $s$-twisted $V$-module is a direct
sum of irreducible ordinary $s$-twisted modules. By $s$-rationality
we mean complete reducibility in the category of admissible
$s$-twisted modules \cite[following Definition~3.3]{DLM}.

Suppose that $V$ is $g$-regular. On an admissible
$g$-twisted module the grading operator and $L(0)$ are commuting
semisimple operators. Their difference commutes with all modes.
On each eigenspace of this difference a decomposition into
irreducible ordinary modules respects the grading. Thus $V$ is $g$-rational. By
\cite[Theorem~8.1(b)--(d)]{DLM}, $V$ is also $g^{-1}$-rational,
and for each twist there are only finitely many isomorphism
classes of irreducible ordinary modules.

\begin{proof}[Proof of Theorem~\ref{th:inverse}]
We construct an ordinary quotient of $R$ using the functionals
in the full dual that satisfy lower truncation. The finite set
of states in Corollary~\ref{cor:finiteset} will allow us to bound
the multiplicities in the resulting $g$-twisted module by
evaluating on generators of $R$.

\smallskip
\noindent\emph{The action on the dual.}
Let $W$ be any weak $g^{-1}$-twisted module. On the full
algebraic dual $W^*$ define the modes by \eqref{eq:contra}.
For $x\in V_d\cap V^\alpha$ and $n\in\alpha+\Z$ this gives
\begin{equation}\label{eq:fulltranspose}
 (x_n f)(w)=(-1)^d\sum_{i\ge0}\frac{1}{i!}
       f\bigl((L(1)^i x)_{2d-n-i-2}w\bigr)
       \qquad(f\in W^*,\ w\in W).
\end{equation}
The sum is finite since $L(1)^i x=0$ for $i>d+D$.
By Li and Sun \cite[Lemma~2.6 and (3.11)--(3.13)]{LS},
these fields satisfy the $g$-twisted Jacobi identity. Indeed,
the opposite fields on $W$ give a right $g^{-1}$-twisted module,
and we take $\sigma_1=g$, $\sigma_2=1$ in their notation.

Following Li \cite[Propositions~2.8 and~3.6]{LiReg}, put
\[
 D(W)=\{f\in W^*: x_n f=0\text{ for each }x
             \text{ and all sufficiently large allowed }n\}.
\]
For fixed $y_m$ and $f\in D(W)$, the commutator formula
\eqref{eq:comm} gives $x_n y_m f=0$ for all sufficiently large
$n$, since only finitely many $x_i y$ occur. Thus $D(W)$ is
stable under all modes and is a weak $g$-twisted module.
For every $c\ge1$ we have an inclusion of vector spaces
\begin{equation}\label{eq:fulldual}
       \bigl(W/U_c(W)\bigr)^*\subseteq D(W).
\end{equation}
Indeed, if $f$ vanishes on $U_c(W)$ and $e>cp(x)$, then
\eqref{eq:fulltranspose} gives
\[
 (o_{-e}(x)f)(w)=(-1)^d\sum_{i\ge0}\frac{1}{i!}
                  f\bigl(o_e(L(1)^i x)w\bigr)=0,
\]
since $p(L(1)^i x)\le p(x)$ for each nonzero $L(1)^i x$.

Let $X$ be an irreducible ordinary $g$-twisted module. To apply
Corollary~\ref{cor:finiteset} to $X$, we must first show that $X$
is $C_2$-cofinite. We begin with $X'$ because $g$-regularity
forces every functional in $D(X')$ to have finite weight support.
Taking $W=X'$ in \eqref{eq:fulldual} and using
$U_1(X')\subseteq C_2^{g^{-1}}(X')$, we obtain
\[
 \bigl(X'/C_2^{g^{-1}}(X')\bigr)^*
 \subseteq D(X')=X=\bigoplus_r X(r)\subseteq (X')^*=\prod_r X(r).
\]
Indeed, $X\cong X''\subseteq D(X')$, and by $g$-regularity
$D(X')$ is spanned by $L(0)$-eigenvectors, each supported in
a single weight space. An infinite-dimensional graded quotient
of $X'$ would have infinitely many nonzero graded pieces, hence
a functional with infinite support. Thus $X'$ is $C_2$-cofinite,
and so is $X$ by Theorem~\ref{th:main}.

\smallskip
\noindent\emph{Transposition and finite multiplicities.}
For a homomorphism $F\colon X\to D(W)$, the transpose on $W$
is given by $(F^{\mathrm t}w)(u)=F(u)(w)$ for $u\in X$.
To bound the multiplicity of $X$ in $D(R)$, we will evaluate
these transposes on generators of $R$. For now, with $W$ arbitrary,
we show that for each fixed $w\in W$ the functionals $F^{\mathrm t}w$
lie in a common finite-dimensional subspace of $X'$ as $F$ varies.
By Corollary~\ref{cor:finiteset} there is a finite set $E$ of
homogeneous $g$-eigenvectors of positive weight such that
\[
 \dim\bigg(X\bigg/\sum_{a\in E,\,n<1-N}a_n X\bigg)<\infty
                          \qquad(N\in\Z_{\ge1}).
\]
Fix $w\in W$. Since $E$ is independent of $N$, we can use
lower truncation on $w$ for the states $L(1)^i a$, $a\in E$,
to determine how large $N$ must be. For $a\in E$ of weight $d$,
\eqref{eq:fulltranspose} gives
\[
 (F^{\mathrm t}w)(a_nu)=(a_n F(u))(w)
  =(-1)^d\sum_{i\ge0}\frac{1}{i!}
       F(u)\bigl((L(1)^i a)_{2d-n-i-2}w\bigr).
\]
As $n\to-\infty$, the index $2d-n-i-2$ tends to $+\infty$.
Since only finitely many nonzero $L(1)^i a$ occur, we can choose
$N\ge1$ so that the sum vanishes for $n<1-N$, uniformly in $a,u$
and $F$. Thus $F^{\mathrm t}w$ factors through the finite-dimensional
graded quotient above, so $F^{\mathrm t}w\in X'$.
For $x\in V_d\cap V^\alpha$ and $n\in-\alpha+\Z$,
\[
 (x_n F^{\mathrm t}w)(u)
 =(-1)^d\sum_{i\ge0}\frac{1}{i!}
       \bigl((L(1)^i x)_{2d-n-i-2} F(u)\bigr)(w)
 = F(u)(x_n w).
\]
The first equality uses \eqref{eq:contra} and $V$-linearity of $F$. For the second
we apply \eqref{eq:fulltranspose} again and use
$\sum_{i+j=k}(-1)^i/(i!j!)=\delta_{k,0}$ as after \eqref{eq:op}.
Thus $F^{\mathrm t}\colon W\to X'$ is a homomorphism for arbitrary $W$.

Now let $r_1,\ldots,r_m$ generate $R$. Taking $W=R$ and a
common $N$ for these generators, we obtain an injection
\[
 \Hom_V(X,D(R))\lhook\joinrel\longrightarrow
 \left[\bigg(X\bigg/\sum_{a\in E,\,n<1-N}a_n X\bigg)^*\right]^{\oplus m},
 \qquad F\longmapsto (F^{\mathrm t}r_i)_{i=1}^m .
\]
Indeed, a homomorphism $R\to X'$ is determined by its values
on the generators, and $F^{\mathrm t}=0$ implies $F=0$.
The target is finite dimensional. By $g$-regularity, $D(R)$
is a direct sum of irreducible ordinary modules. The inclusions
of the copies of $X$ are linearly independent in $\Hom_V(X,D(R))$,
so $X$ has finite multiplicity. Since only finitely many
isomorphism classes occur, the sum is finite.

\smallskip
\noindent\emph{The largest ordinary quotient.}
Taking $F$ to be the inclusions of these summands shows that
evaluation defines a homomorphism
\[
       R\longrightarrow D(R)',\qquad r\longmapsto(f\mapsto f(r)).
\]
Denote its kernel by $K$. Its image $R/K$ is a submodule of a
finite direct sum of irreducible ordinary modules and hence is
itself such a sum. By \eqref{eq:fulldual}, every functional on
$R/U_c(R)$ vanishes on $K$, so $K\subseteq U_c(R)$ for every
$c\ge1$. The inclusions proved after Proposition~\ref{prop:deep},
\[
 U_1(R)\subseteq C_1^{g^{-1}}(R),\qquad
 U_{1+2\ell(j-2)}(R)\subseteq C_j^{g^{-1}}(R)\quad(j\ge2),
\]
give $K\subseteq C_j^{g^{-1}}(R)$ for every $j\ge1$.
The projection onto $R/K$ carries each defining sum onto the
corresponding sum for $R/K$. This proves the two isomorphisms.
Each summand of $R/K$ is isomorphic to the contragredient of
an irreducible ordinary $g$-twisted module. Proposition~\ref{prop:deep}
and the same inclusions give both finiteness assertions.

On any ordinary module all three intersections in the statement
vanish. Indeed, the modes defining $U_c$ have degrees greater
than $c/(2\ell)$, and those defining $C_j$ for $j\ge2$ have
degrees greater than $j-2-D$. The weights in each coset of
$\ell^{-1}\Z$ are bounded below, so neither sum meets a fixed
weight space nontrivially for large $c$ or $j$, respectively.
Applying this to $R/K$ identifies the three intersections with $K$.
Every homomorphism to an ordinary target therefore kills $K$,
and $R$ is ordinary exactly when $K=0$.

Suppose $R/K\ne0$. In any coset containing a weight of $R/K$,
the lowest weight space meets both $U_c(R/K)$ and
$C_1^{g^{-1}}(R/K)$ trivially, since the defining modes have
positive degree. For $j\ge2$, if
$C_j^{g^{-1}}(R/K)=R/K$, Proposition~\ref{prop:positive}
would give $P_{j-1}(R/K)=R/K$. This is impossible since the
modes defining $P_{j-1}$ have degree greater than $j-1$.

We have shown that $K\subseteq U_c(R)$. To prove $K=U_c(K)$,
it suffices by \eqref{eq:fulldual} to show that $D(K)=0$.
Otherwise $K$ would have an irreducible ordinary quotient.
We will show that the quotient map would extend to $R$,
contradicting the universal property of $R/K$.

Suppose that $D(K)\ne0$. By $g$-regularity it contains
an irreducible ordinary summand $X$. Transpose the inclusion
$F\colon X\to D(K)$ as above, taking $W=K$. The resulting map
$F^{\mathrm t}\colon K\to X'$ is nonzero, hence surjective.
We obtain an exact sequence
\[
       0\longrightarrow X'\longrightarrow R/\ker F^{\mathrm t}
        \longrightarrow R/K\longrightarrow0 .
\]
The operator $L(0)$ acts locally finitely on the middle term.
For each vector, some nonzero polynomial in $L(0)$ sends it into $X'$, where a
second nonzero polynomial annihilates it. The generalized weights
lie in the union of the weights of the two end terms. Grading
relative to the lowest weight in each coset makes the middle term
admissible and $X'$ a graded submodule. By $g^{-1}$-rationality
the sequence splits. Composing the quotient map from $R$ with a
retraction onto $X'$ gives a homomorphism nonzero on $K$, a
contradiction. Thus $D(K)=0$. Applying \eqref{eq:fulldual} to $K$
gives $U_c(K)=K$ and hence $C_j^{g^{-1}}(K)=K$.
\end{proof}

\subsection{Regularity of the inverse twist}
\begin{lemma}\label{lem:regular}
Let $s$ be an automorphism of $V$ of finite order. Suppose that
$V$ is $s$-rational and that every irreducible weak $s$-twisted
$V$-module is ordinary. Then $V$ is $s$-regular.
\end{lemma}
\begin{proof}
By \cite[Theorem~8.1(b) and~(c)]{DLM}, the weights of all
irreducible ordinary $s$-twisted modules form a set $\Sigma$
contained in finitely many translates of $\ell^{-1}\Z_{\ge0}$.
We first prove that $L(0)$ acts locally finitely on every weak
$s$-twisted module. The resulting generalized weight spaces will
give an admissible grading.

Fix $w\ne0$ in a weak $s$-twisted module. We want to impose
$L(0)w=\lambda w$ in a quotient so that, if $w$ survives,
we can use the restriction $\lambda\in\Sigma$. Since $L(0)$
does not in general commute with the modes, we keep track of
the degree of each word and subtract this degree from $L(0)$.
For $d\in\ell^{-1}\Z$ let $P_d$ be the span of the $Xw$ with $X$ a word of total
degree $d$. These spaces may overlap. Form their external direct
sum $P=\bigoplus_d P_d$, letting modes of degree $e$ act from
$P_d$ to $P_{d+e}$. The identities are homogeneous in total
degree, so $P$ is a weak
$s$-twisted module. Summing the components maps $P$ onto the
submodule generated by $w$. See \cite[Corollary~3.4]{DY} for a
related construction for simple $V$ and $s=1$. The copy of $w$
in $P_0$ generates $P$. The relation $[L(0),x_n]=(\deg x_n)x_n$
shows that $D|_{P_d}=L(0)-d$ defines a module endomorphism.

If $P/(D-\lambda)P\ne0$, it is generated by the image of $w$,
of weight $\lambda$. By Zorn's lemma this cyclic module has an
irreducible quotient in which the generator survives. Hence
$\lambda\in\Sigma$ by hypothesis. For $\lambda\notin\Sigma$,
taking the degree-zero component in $w\in(D-\lambda)P$ gives
$w=(L(0)-\lambda)w_\lambda$ for some $w_\lambda\in P_0$.
There are only countably many words in modes of a homogeneous
eigenbasis of $V$, so $P_0$ has at most countable dimension.
Since $\C\setminus\Sigma$ is uncountable, there is a nontrivial
finite relation $\sum_i c_i w_{\lambda_i}=0$ with distinct
$\lambda_i$. Applying $\prod_i(L(0)-\lambda_i)$ gives
\[
        p(L(0))w=0,\qquad p(z)=\sum_i c_i\prod_{j\ne i}(z-\lambda_j).
\]
Evaluating at the $\lambda_i$ gives $p\ne0$. The same relation
holds in the original module, so $\dim\C[L(0)]w<\infty$.

Every generalized weight is an eigenvalue. Taking an irreducible
quotient of the submodule generated by an eigenvector shows
that this weight belongs to $\Sigma$. In each occupied coset
of $\ell^{-1}\Z$ there is therefore a lowest weight. Grading
the generalized weight spaces relative to these lowest weights
makes the module admissible, since a mode of degree $e$ sends
the generalized weight space of weight $\lambda$ into that of
weight $\lambda+e$.
By $s$-rationality and \cite[Theorem~8.1(c)]{DLM}, the module
is a direct sum of simple admissible modules, all ordinary.
On each summand
$L(0)$ and the grading operator are commuting diagonalizable
operators. Their difference commutes with all modes and is
therefore scalar, since its eigenspaces are graded submodules.
Every submodule is $L(0)$-stable, hence graded, so each summand
is irreducible as a weak twisted module.
\end{proof}

\Needspace{12\baselineskip}
\begin{corollary}\label{cor:regular}
Let $g$ be an automorphism of $V$ of finite order and suppose
that $V$ is $g$-regular. Among the nonzero quotients $A=V/I$
by $g$-stable ideals, consider those admitting a faithful
irreducible weak $g^{-1}$-twisted module. Here $g$ also denotes
the induced automorphism of $A$. The following conditions are
equivalent.
\begin{enumerate}[label=\textup{(\roman*)},leftmargin=2.3em]
\item $V$ is $g^{-1}$-regular.
\item The same ideals of $V$ occur as annihilators of irreducible
weak $g$-twisted modules and of irreducible weak $g^{-1}$-twisted
modules.
\item Every such $A$ admits a faithful weak $g$-twisted $A$-module.
\item $A'$ is $C_2$-cofinite for every such $A$.
\item $R/C_2^{g^{-1}}(R)\ne0$ for every nonzero finitely generated
weak $g^{-1}$-twisted $V$-module $R$.
\end{enumerate}
\end{corollary}
\begin{proof}
Under \textup{(i)} the irreducible weak modules for both twists
are ordinary. Taking contragredients interchanges the twists and
preserves the annihilator, proving \textup{(ii)}. Now write
$A=V/I$. By the choice of $A$, the ideal $I$ is the annihilator
of an irreducible weak $g^{-1}$-twisted $V$-module. Under
\textup{(ii)} it is also the annihilator of an irreducible weak
$g$-twisted $V$-module. This module is faithful over $A$, proving
\textup{(iii)}.

Assume \textup{(iii)} and fix such a quotient $A$. Let $W$ be a
faithful weak $g$-twisted $A$-module.
By $g$-regularity, $W$ is a direct sum of irreducible ordinary
$g$-twisted $V$-modules, all of which factor through $A$.
Only finitely many isomorphism classes occur. The annihilators
in $A$ of representatives of these classes have zero intersection
by faithfulness of $W$. Since $A$ admits a faithful irreducible
weak $g^{-1}$-twisted module, Lemma~\ref{lem:domain} implies that
a finite intersection of nonzero ideals of $A$ is nonzero.
Thus some irreducible summand $X$ is faithful over $A$.
Its contragredient $X'$ is irreducible and ordinary, hence cyclic
and $C_2$-cofinite by Theorem~\ref{th:inverse}. Moreover,
$\operatorname{Ann}_V X'=\operatorname{Ann}_V X=I$
by \eqref{eq:contra}. Applying the implication
$\textup{(a)}\Rightarrow\textup{(b)}$ of Theorem~\ref{th:ideal}
to $X'$ with quotient $A=V/I$ gives \textup{(iv)}.

Under \textup{(iv)}, Theorem~\ref{th:ideal} applied with
$A=V/\operatorname{Ann}_V R$ makes every irreducible weak
$g^{-1}$-twisted module $R$ ordinary. As observed in
Section~\ref{sec:inverse}, $V$ is $g^{-1}$-rational, so
Lemma~\ref{lem:regular} gives \textup{(i)}.

Assume \textup{(i)} and let $R$ be as in \textup{(v)}.
A finite set of generators is contained in a finite sum of
irreducible ordinary summands, so $R$ is ordinary. Thus $K=0$
in Theorem~\ref{th:inverse}, and $R\ne0$ gives
$R/C_2^{g^{-1}}(R)\ne0$.
Conversely, assume \textup{(v)} and let $R$ be an irreducible weak
$g^{-1}$-twisted module. Since $R$ is cyclic,
$C_2^{g^{-1}}(R)\ne R$. The submodule $K$ in
Theorem~\ref{th:inverse} is therefore proper, so $K=0$
and $R$ is ordinary. Lemma~\ref{lem:regular} again gives \textup{(i)}.
\end{proof}

\Needspace{6\baselineskip}
\begin{remark}\label{rem:inverse}
Let $R$ be an irreducible weak $g^{-1}$-twisted module that is
not ordinary and set $A=V/\operatorname{Ann}_V R$. By
Theorem~\ref{th:ideal}, $A'$ is not $C_2$-cofinite. Applying
the same theorem to $A$ shows that $A$ admits no faithful
$C_2$-cofinite irreducible ordinary twisted module for
\emph{any} automorphism of finite order. If $V$ is $g$-regular,
Theorem~\ref{th:inverse} gives $R=C_j^{g^{-1}}(R)$ for all
$j\ge1$. Since $g$-regularity implies $g^{-1}$-rationality,
Lemma~\ref{lem:regular} shows that Conjecture~\ref{conj:inverse}
is equivalent to ruling out such an $R$ for every $g$-regular
$V$.\remarkend
\end{remark}

For $V$ of CFT type, see Abe, Buhl and Dong
\cite[Theorem~4.5]{ABD} for the untwisted equivalence and
Yamauchi \cite[Theorem~3.7]{Yam} for the sufficiency of
$g$-rationality and $C_2$-cofiniteness. Sun and Yang
\cite[p.~3]{SY} report the equivalence for unitary $V$ of CFT type.

\Needspace{15\baselineskip}
\begin{corollary}\label{cor:simplereg}
Let $V$ be a vertex operator algebra and $g$ an automorphism of
finite order. If $V$ is $C_2$-cofinite and $g$-rational, it is
both $g$-regular and $g^{-1}$-regular. Conversely, suppose that
$V$ is simple and admits a nonzero weak $g$-twisted module. Then
\[
 V\text{ is }g\text{-regular}
 \quad\Longleftrightarrow\quad
 V\text{ is }g\text{-rational and }C_2\text{-cofinite}.
\]
In particular, under these hypotheses $g$-regularity implies
$g^{-1}$-regularity. If both twists admit nonzero weak modules,
the two regularity conditions are equivalent for simple $V$.
\end{corollary}
\begin{proof}
Every quotient of a $C_2$-cofinite $V$ is $C_2$-cofinite.
For an irreducible weak module for either twist, take $I=A$
in Theorem~\ref{th:ideal}. The module is therefore ordinary.
Apply Lemma~\ref{lem:regular} to both twists, using
\cite[Theorem~8.1(d)]{DLM} for $g^{-1}$-rationality.

Conversely, $g$-regularity implies $g$-rationality as shown in
Section~\ref{sec:inverse},
and the given nonzero weak module has an irreducible ordinary
summand $X$. Its contragredient $X'$ is $C_2$-cofinite by
Theorem~\ref{th:inverse}, since $X'$ is irreducible and hence
cyclic. Corollary~\ref{cor:simple} now shows that $V$ is
$C_2$-cofinite.
Interchange the twists to finish the proof.
\end{proof}

\section{Graded dimensions and permutation twists}\label{sec:characters}

Let $M$ be a $C_2$-cofinite irreducible ordinary $g$-twisted
$V$-module and put $A=V/\operatorname{Ann}_V M$. As in
Section~\ref{sec:sim}, we use the degrees of $M$ relative
to its lowest weight and the conformal weights of $A$. For
$t>0$ we therefore have
\[
     Z_M(t)=\sum_{r\in\ell^{-1}\Z_{\ge0}}e^{-tr}\dim M(r),\qquad
     Z_A(t)=\sum_{d\ge-D}e^{-td}\dim A_d .
\]

\Needspace{7\baselineskip}
\begin{corollary}\label{cor:twocharacters}
For $M$ and $A$ as above, there is a constant $C>0$ such that
for all $0<t\le1$,
\[
           C^{-1}Z_M(t)\le Z_A(t)\le C Z_M(t),\qquad
           Z_A(t)+Z_M(t)\le e^{C/t}.
\]
In particular, for some $C'>0$,
\[
 \dim M(r)\le e^{C'\sqrt{r+1}}\quad(r\in\ell^{-1}\Z_{\ge0}),\qquad
 \dim A_d\le e^{C'\sqrt{d+1}}\quad(d\ge0).
\]
\end{corollary}
\begin{proof}
The comparison follows from \eqref{eq:uniform}. By
Theorem~\ref{th:ideal} and \eqref{eq:Scyclic}, a lowest weight
vector generates $M$ over the $C_2$-cofinite subalgebra
$\C\vac+S$. Thus \eqref{eq:spancount} gives $Z_M(t)\le e^{C_1/t}$.
The bound for the sum follows by increasing the constant.
Now $\dim M(r)\le e^{tr+C/t}$. Take $t=1/\sqrt{r+1}$ and argue
similarly for $A_d$.
\end{proof}

\Needspace{8\baselineskip}
\begin{remark}[A refinement of the spanning bound]\label{rem:filtration}
For a word $X=x^1_{n_1}\cdots x^a_{n_a}$ in modes of homogeneous
$g$-eigenvectors of $A$, put $\deg_G X=\sum_i\max\{1,\wt x^i\}$.
Set $G_{-1}M=0$ and, for integers $j\ge0$, let
\[
       G_jM=\Span\{Xu:u\in M(0),\ \deg_G X\le j\}.
\]
By the quadratic lower bound on total degree following
Lemma~\ref{lem:spanning}, words in a fixed finite set of states
of $\C\vac+S$ of length $O(\sqrt{r+1})$ suffice to span $M(r)$
from $M(0)$. Thus $M(r)\subseteq G_{\floor{K\sqrt{r+1}}}M$ for
some $K$.

In each $G_jM/G_{j-1}M$ we may choose a homogeneous basis represented
by $Xu$ with $\deg_G X=j$ and strictly decreasing positive mode
degrees. Indeed, modes commute modulo lower filtration degree.
Moving a mode of nonpositive degree to the right gives zero
in the quotient, since it either preserves or annihilates $M(0)$.
For equal adjacent degrees, \eqref{eq:split} either shortens
the word without increasing $\deg_G X$ or replaces $e,e$ by
$e+i,e-i$ with $i>0$, up to reordering. At fixed length the
latter operation increases the sum of the squares of the
degrees by $2i^2$. For positive degrees of sum $r$ this sum
of squares is bounded by $r^2$, so the process terminates.

For some $K'>0$ independent of $t$, the basis vectors with
$\deg_G X\le K'/t$ account for at least half of $Z_M(t)$ for
$0<t\le1$. Indeed, Corollary~\ref{cor:twocharacters} gives
\[
 \sum_{\substack{r\in\ell^{-1}\Z_{\ge0}\\r>L/t^2}} e^{-tr}\dim M(r)
 \le e^{-L/(2t)}Z_M(t/2)\le e^{(2C-L/2)/t}.
\]
Choose $L$ so large that the last term is less than $1/2$
throughout this range of $t$. Since $Z_M(t)\ge1$ and
$K\sqrt{r+1}\le K\sqrt{L+1}/t$ for $r\le L/t^2$, we can take
$K'=K\sqrt{L+1}$.\remarkend
\end{remark}

\subsection{Permutation twists and asymptotic growth}
For a $k$-cycle, the permutation twist divides relative weights by
$k$, replacing $t$ by $t/k$. The tensor power replaces $Z_A(t)$
by $Z_A(t)^k$. The comparison determines the leading term
of $\log Z_A(t)$.

\Needspace{10\baselineskip}
\begin{theorem}\label{th:scale}
Let $V$ be a vertex operator algebra, $g$ an automorphism of
finite order and $M$ a $C_2$-cofinite irreducible ordinary
$g$-twisted $V$-module. Put $A=V/\operatorname{Ann}_V M$.
For some $a\ge0$, positive unless $A=\C\vac$, we have
\[
          \log Z_M(t)=a/t+O(1),\qquad
          \log Z_A(t)=a/t+O(1)\qquad(t\downarrow0).
\]
\end{theorem}
\begin{proof}
If $A=\C\vac$, then $M$ is one dimensional and
$Z_A(t)=Z_M(t)=1$. Assume henceforth that $A\ne\C\vac$.
To use Corollary~\ref{cor:twocharacters} we first show that
the permutation twist of $S$ is faithful and $C_2$-cofinite,
where $S$ is the least nonzero ideal of $A$.

By \cite[Lemma~6.1]{BDM}, a tensor product of irreducible
twisted modules is irreducible. In the ordinary case this also
follows from Lemma~\ref{lem:diagonal}. Write a nonzero tensor as
$\sum_{i=1}^m u_i\otimes v_i$ with $v_1\ne0$ and the $u_i$
linearly independent. A linear combination of words in the
first factor sends $(u_1,\ldots,u_m)$ to $(u_1,0,\ldots,0)$.
The resulting tensor $u_1\otimes v_1$ generates the tensor product.

By Theorem~\ref{th:ideal} and Lemma~\ref{lem:domain}, $S$ is a
faithful $C_2$-cofinite irreducible ordinary $A$-module.
Every nonzero ideal of $A^{\otimes k}$ contains $S^{\otimes k}$.
Starting with a nonzero vector in the ideal, apply a mode from
$S$ in each factor in turn, keeping the result nonzero. At each
step write the vector as $\sum_j a_j\otimes b_j$ with $a_1\ne0$
and the $b_j$ linearly independent in the other factors.
Lemma~\ref{lem:domain} supplies a mode from $S$ acting nontrivially
on $a_1$. After $k$ steps the resulting vector generates
$S^{\otimes k}$ by irreducibility.

For $k\ge2$ let $P_k(S)$ be the twisted $A^{\otimes k}$-module
constructed on $S$ by Barron, Dong and Mason for the cycle
$\sigma=(1\,2\,\dots\,k)$. They pair the indices $r/k+\Z$
with the eigenvalue $e^{-2\pi i r/k}$ of $\sigma$
\cite[p.~12]{BDM}. In our convention $P_k(S)$ is therefore
$\sigma^{-1}$-twisted. By
\cite[Theorem~3.9 and its proof]{BDM} it is irreducible and
ordinary, with
\[
       L_{P_k(S)}(0)=\frac1k L_S(0)+
                         \frac{(k^2-1)c_A}{24k}\,\mathrm{id},
\]
where $c_A$ is the central charge of $A$.

To compare $Z_{P_k(S)}(t)$ with $Z_A(t)^k$ via
Corollary~\ref{cor:twocharacters}, we need the quotient
$A^{\otimes k}/\operatorname{Ann}_{A^{\otimes k}}P_k(S)$
to be the full tensor product. We therefore prove that $P_k(S)$
is faithful. Let $\pi$ be the quotient map and let $J_i$ be the
ideal with $S$ in factor $i$ and $A$ elsewhere.
By \cite[(2.7) and p.~13]{BDM}, the field of a nonzero lowest
weight vector $u\in S$ placed in the first factor is
\[
        Y_S(\Delta_k(z)u,z^{1/k})
           =k^{-\wt u}z^{(1/k-1)\wt u}Y_S(u,z^{1/k})\ne0 ,
\]
since $L(j)u=0$ for $j>0$ and $S$ is faithful. Thus
$\pi(J_1)\ne0$, and by equivariance $\pi(J_i)\ne0$ for all $i$.
Applying Lemma~\ref{lem:domain} repeatedly in the quotient,
choose $v_i\in J_i$ and integers $n_1,\ldots,n_{k-1}$ with
$\pi\bigl((v_1)_{n_1}\cdots(v_{k-1})_{n_{k-1}}v_k\bigr)\ne0$.
Since each $J_i$ is an ideal, the product before projection lies in
$\bigcap_i J_i=S^{\otimes k}$. Thus $\ker\pi$ does not contain
$S^{\otimes k}$ and must be zero.

Since weights are bounded below and have finite multiplicities,
\eqref{eq:contra} gives $(A^{\otimes k})'\cong(A')^{\otimes k}$ as
$A^{\otimes k}$-modules. By Theorem~\ref{th:ideal}, $A'$ is
$C_2$-cofinite. So is its tensor power, whose $C_2$-space contains
all tensors with a factor in $C_2(A')$. Theorem~\ref{th:ideal},
applied to the faithful irreducible twisted module $P_k(S)$
with quotient $A^{\otimes k}$, now gives its $C_2$-cofiniteness.

Recall that $Z_S$ and $Z_{P_k(S)}$ use weights relative to
the respective lowest weights, whereas $Z_A$ uses the original
conformal weights. In particular, if $S=A$ and $h_S$ is its
lowest weight, then $Z_S(t)=e^{t h_S}Z_A(t)$.
By Corollary~\ref{cor:twocharacters} applied to $P_k(S)$ and to
$S$, and the formula for $L_{P_k(S)}(0)$,
\[
             Z_A(t)^k\asymp Z_{P_k(S)}(t)
                         =Z_S(t/k)\asymp Z_A(t/k).
\]
Here $\asymp$ means that the ratio is bounded above and below by
positive constants for $0<t\le1$ with $k$ fixed. The series for
$Z_A(t)$ converges locally uniformly for $t>0$, by comparison
with its value at any smaller positive argument. Thus
$F(x)=\log Z_A(1/x)$ is continuous on $[1,\infty)$ and satisfies
$|F(kx)-kF(x)|\le b_k$ for $x\ge1$.
The successive differences of $2^{-n}F(2^n x)$ are bounded by
$2^{-n-1}b_2$, so this sequence converges uniformly to a continuous
function $G$ with $|G-F|\le b_2$. For each fixed $k\ge2$,
\[
 \big|2^{-n}F(2^n kx)-k\,2^{-n}F(2^n x)\big|\le 2^{-n}b_k .
\]
Thus $G(kx)=kG(x)$ without any uniformity in $k$. For integers
$p\ge q\ge1$ we get $qG(p/q)=G(p)=pG(1)$, so $G(x)=xG(1)$
by continuity. Taking $a=G(1)$ proves the formula for $A$,
and comparison gives the same leading term for $M$.

Since $Z_A(t)\ge1$, we have $a\ge0$. If $a=0$, then $Z_A(t)$
is bounded near zero. Letting $t\downarrow0$ in each finite
partial sum shows that $\dim A<\infty$. Then
$T$ is nilpotent because it raises weight. By the derivative
property every field is a polynomial in $z$. In particular
$L(0)=0$, whence $T=[L(0),T]=0$ and all fields are constant.
The resulting finite-dimensional commutative algebra has no
zero divisors by Lemma~\ref{lem:domain}. Over $\C$ it must
therefore equal $\C\vac$, contrary to our~assumption.
\end{proof}

\Needspace{9\baselineskip}
\subsection{Characters and quantum dimensions}
To obtain a limit from the bounds in
Corollary~\ref{cor:twocharacters}, we use ordinary characters.
For an ordinary module $X$ of lowest weight $h_X$ and central
charge $c$, write
\[
 \chi_X(\tau)=\operatorname{tr}_X e^{2\pi i\tau(L(0)-c/24)},
 \qquad
 \chi_X\bigl(it/(2\pi)\bigr)=e^{-t(h_X-c/24)} Z_X(t),
\]
where $Z_X$ uses weights relative to $h_X$. We define quantum
dimension by a ratio of characters as in
\cite[Definition~3.1]{DJX} and \cite[Section~4.1]{DRX}.

\Needspace{15\baselineskip}
\begin{corollary}\label{cor:qdim}
Let $V$ be simple, $C_2$-cofinite and of CFT type. There is
a constant $a_V\ge0$ such that for every finite-order automorphism
$g$ and every irreducible weak $g$-twisted $V$-module $M$, the
module $M$ is ordinary and
\[
       \chi_M\bigl(it/(2\pi)\bigr)\sim d_M e^{a_V/t}
                         \qquad(t\downarrow0)
\]
for some $d_M>0$. In particular,
\[
       \operatorname{qdim}_V M
          :=\lim_{y\downarrow0}\frac{\chi_M(iy)}{\chi_V(iy)}
           =\frac{d_M}{d_V}\in(0,\infty).
\]
\end{corollary}
\begin{proof}
By Corollary~\ref{cor:simple}, $M$ is ordinary and $C_2$-cofinite.
Since $V$ is simple, $M$ is faithful. In Theorem~\ref{th:scale},
$a_V=\lim_{t\downarrow0}t\log Z_V(t)$ is independent of $M$ and $g$.

Suppose first that $g=1$. By \cite[Theorem~4.7]{Li}, $V$ is
finitely strongly generated. Since $V/C_2(V)$ has degree-zero
part $\C\vac$ and nilpotent positive-degree ideal, the associated
variety of $V$ is a point. Thus $V$ is quasi-lisse. By Arakawa,
van~Ekeren and Moreau \cite[Definition~2.1 and Proposition~2.6]{AEM},
$M$ admits an asymptotic datum, so
\[
       \chi_M\bigl(it/(2\pi)\bigr)
         \sim d_M\bigl(t/(2\pi)\bigr)^{w_M/2}
                     \exp\bigl(\pi^2\gamma_M/(6t)\bigr)
\]
with $w_M,\gamma_M$ real. Since $\chi_M(it/(2\pi))/Z_M(t)\to1$
and $Z_M(t)>0$, the leading coefficient $d_M$ is positive.
Taking logarithms of absolute values and using
Theorem~\ref{th:scale}, we obtain
\[
 \frac{a_V}{t}+O(1)=\log Z_M(t)
       =\frac{\pi^2\gamma_M}{6t}+\frac{w_M}{2}\log t+O(1).
\]
Multiplication by $t$ and passage to the limit give
$\pi^2\gamma_M/6=a_V$. The bounded remainder then forces
$w_M=0$. This applies in particular to $M=V$.

For general $g$, the fixed-point subalgebra $V^g$ is of CFT type and is
$C_2$-cofinite by Miyamoto's cyclic orbifold theorem
\cite[Main Theorem]{MiO}. It is also simple. Indeed, any
nonzero $b\in V^g$ generates $V$ under single modes by
Remark~\ref{rem:modes}\ref{rem:single}. Averaging over $\langle g\rangle$ shows
that $b$ generates $V^g$ as a $V^g$-module.

Decompose $M$ according to weights modulo $\Z$. Each nonzero
summand $Y$ is an irreducible ordinary $V^g$-module. Indeed, for
any $0\ne w\in Y$ the vectors $x_n w$ span $M$ by
Remark~\ref{rem:modes}\ref{rem:single}. Since $\deg x_n\equiv -n\pmod{\Z}$, projection
onto $Y$ retains precisely the terms with integral mode indices.
By our convention these come from $x\in V^0=V^g$. Hence $w$
generates $Y$ over $V^g$.

There are at most $\ell$ summands. Since $V^g$ and $V$ share
the conformal vector, the untwisted case for $V^g$ gives
\[
          \chi_M\bigl(it/(2\pi)\bigr)
             =\sum_Y\chi_Y\bigl(it/(2\pi)\bigr)
             \sim\Bigl(\sum_Y d_Y\Bigr)e^{a_{V^g}/t}.
\]
Put $d_M=\sum_Y d_Y>0$. Taking $t$ times the logarithm of the
absolute value and using Theorem~\ref{th:scale} over $V$, we
obtain $a_{V^g}=a_V$. Dividing by the asymptotic formula for $V$
and putting $t=2\pi y$ gives the claimed limit.
\end{proof}

\Needspace{12\baselineskip}

\section{Faithful modules and finite generation}\label{sec:examples}

For nonsimple $V$, even a faithful $C_2$-cofinite irreducible
ordinary twisted module need not force $V$ to be $C_2$-cofinite.
We keep an ideal fixed to ensure cofiniteness of the module and
vary the quotient to control finite generation of the algebra.

\begin{theorem}\label{th:examples}
There exist vertex operator algebras $V$ of CFT type with
$\dim\bigl(V/C_2(V)\bigr)=\infty$ and the following property.
For every integer $k\ge1$, there are an automorphism $g$ of $V$
of order $k$ and a faithful irreducible ordinary $g$-twisted
$V$-module $M$ such that both $M$ and $M'$ are $C_2$-cofinite.
One can choose $V$ to be finitely strongly generated or to
have no finite generating set as a vertex algebra.
\end{theorem}

\subsection{Subalgebras containing a fixed ideal}
Let $D$ denote the triplet vertex operator algebra $\mathcal W_{2,3}$
of central charge zero. By the results of Adamovi\'c and Milas
\cite[Proposition~5.4, Theorem~7.2 and Proposition~8.2]{AM},
$D$ is of CFT type and $C_2$-cofinite. The ideal $R$ generated by
its conformal vector $\omega_D$ is an irreducible $D$-module, and
$D/R=\C\vac$. In particular, $R$ acts nontrivially on itself since
$(\omega_D)_1\omega_D=2\omega_D$.

Take a simple $C_2$-cofinite vertex operator algebra $U$ of
CFT type and set $A=D\otimes U$ and $S=R\otimes U$.
Let $\pi:A\longrightarrow A/S\cong U$ be the quotient map.
For any vertex subalgebra $Q\subseteq U$ containing $\omega_U$, put
\begin{equation}\label{eq:preimage}
       V(Q)=\pi^{-1}(Q)=S\oplus(\C\vac_D\otimes Q).
\end{equation}
Since $\omega_A=\omega_D\otimes\vac_U+\vac_D\otimes\omega_U$
lies in $V(Q)$, the inclusion is conformal.

\Needspace{6\baselineskip}
\begin{lemma}\label{lem:preimage}
With $D,R,U$ and $V(Q)$ as above, let $h$ be a finite-order
automorphism of $U$ preserving $Q$, and let $N$ be an irreducible
ordinary $h$-twisted $U$-module. Set $g=(1\otimes h)|_{V(Q)}$.
Then $M=R\otimes N$ restricts to
a faithful irreducible ordinary $g$-twisted $V(Q)$-module.
Both this restriction and its contragredient are $C_2$-cofinite.
\end{lemma}

\begin{proof}
Both $S$ and $M$ are irreducible over $A$, with twist
$1\otimes h$ on $M$, by the tensor product argument in
Theorem~\ref{th:scale}. Any ideal of $A$ not contained in $S$
maps onto $U$ by simplicity. Such an ideal contains $\vac_A$
by taking the weight-zero component of a lift of $\vac_U$,
since $A_0=\C\vac_A$. Thus $S$ is the only nonzero proper ideal.
For $0\ne v\in N$ we have
$(\omega_D\otimes\vac_U)_1(\omega_D\otimes v)=2\omega_D\otimes v\ne0$.
Hence $S$ acts nontrivially on $M$, so $\operatorname{Ann}_A M=0$.

Both factors of $A$ are $C_2$-cofinite, and hence so is $A$.
Applying Theorem~\ref{th:ideal} to $M$ over $A$, first with
$I=A$ in \textup{(c)} and then with the least nonzero ideal
$S$, gives $C_2$-cofiniteness of $\C\vac_A+S$.
By \eqref{eq:Scyclic} every nonzero vector of $M$ generates it
over this subalgebra, hence over $V(Q)$. The restriction is faithful, and
it is ordinary since $V(Q)$ contains $\omega_A$. As $S$ is
also an ideal of $V(Q)$, Theorem~\ref{th:ideal}\textup{(c)}
with $I=S$ gives $C_2$-cofiniteness over $V(Q)$. Apply
Theorem~\ref{th:main} to the contragredient pair.
\end{proof}

\subsection{Lattice vertex algebras and submonoids of the lattice}
Take $U=V_L$ for the orthogonal sum
$L=\Z\alpha\oplus\Z\beta$ with $(\alpha,\alpha)=(\beta,\beta)=2$.
We use the usual lattice construction \cite{FLM}, with trivial
cocycle since all pairings in $L$ are even. Write $H$ for the
rank-two Heisenberg vertex operator algebra. The decomposition
$U=\bigoplus_{\gamma\in L} H e^\gamma$ is by charge, and mode
products add charges. Here $H e^\gamma$
is the Heisenberg Fock module generated by $e^\gamma$, of lowest
weight $(\gamma,\gamma)/2$. Since the Heisenberg zero modes
separate the charges, polynomial interpolation in these operators
projects any given vector onto each of its charge components.
Thus a nonzero ideal contains $P e^\gamma$ for some nonzero
polynomial $P$ in the creation operators. For $n>0$,
$\alpha(n)/(2n)$ acts as differentiation with respect to
$\alpha(-n)$, and similarly for $\beta$. Choose a monomial of
maximal total degree in $P$ and apply the partial derivatives
prescribed by its exponents. This gives a nonzero multiple of
$e^\gamma$. A mode of $e^{-\gamma}$ then gives the vacuum, proving
simplicity.

The rank-one factor $V_{\Z\alpha}$ is strongly generated by
$a=\alpha(-1)\vac$ and $e^{\pm\alpha}$. Indeed,
the leading term of $Y(e^\alpha,z)e^{n\alpha}$ for $n\ge0$ is
$z^{2n}e^{(n+1)\alpha}$, and similarly for $-\alpha$.
In the $C_2$-algebra the two exponential classes have square zero.
Their product is $\bar a^2/2$, since
\[
         (e^\alpha)_{-1}e^{-\alpha}
           =\tfrac12\big(\alpha(-1)^2+\alpha(-2)\big)\vac ,
         \qquad \alpha(-2)\vac=Ta\in C_2(V_{\Z\alpha}).
\]
Thus $\bar a^4=0$, proving $C_2$-cofiniteness in rank one
and hence for $U$.

For $k\ge1$ set $\mu=\alpha/(2k)$. On $H e^\gamma$ let $h$
act by $\exp(-2\pi i(\mu,\gamma))$. Since charges add and
$(\mu,\alpha)=1/k$, $(\mu,\beta)=0$, this defines an
automorphism of order $k$. On $N=\bigoplus_{\lambda\in L} H e^{\lambda+\mu}$
the standard lattice fields satisfy
\[
 Y_N(e^\gamma,z)e^{\lambda+\mu}
 =z^{(\gamma,\lambda+\mu)}
   \exp\!\left(\sum_{n\ge1}\frac{z^n}{n}\gamma(-n)\right)
   e^{\gamma+\lambda+\mu}\qquad(\gamma,\lambda\in L).
\]
We claim that $N$ is an irreducible ordinary $h$-twisted $U$-module.
To verify the twisted Jacobi identity, temporarily set $\mu=t\alpha$
and identify $P e^{\lambda+\mu}$ with $P e^\lambda$ for each
monomial $P$ in the Heisenberg creation operators. Under this
identification the lattice construction gives, for $a\in\C\otimes_{\Z}L$,
\[
 Y_N(e^\gamma,z)=z^{(\mu,\gamma)}Y_U(e^\gamma,z),\qquad
 Y_N(a(-1)\vac,z)=Y_U(a(-1)\vac,z)+(a,\mu)z^{-1}\mathrm{id}.
\]
For $a_i\in\C\otimes_{\Z}L$ and $r_i\in\Z_{\ge1}$ the normal
ordering formula gives
\[
 Y_N(a_1(-r_1)\cdots a_s(-r_s)e^\gamma,z)
 =\mathopen{:}\left(\prod_{i=1}^s
    \frac{\partial_z^{r_i-1}Y_N(a_i(-1)\vac,z)}{(r_i-1)!}\right)
    Y_N(e^\gamma,z)\mathclose{:}\,.
\]
Here the Heisenberg zero modes are placed to the right of
$Y_N(e^\gamma,z)$. Thus, after removing $z^{(\mu,\gamma)}$,
the field of any state of charge $\gamma$ is a polynomial in $t$
whose coefficients are fixed fields on $U$ with integral powers
of $z$. On each fixed vector these finitely many fields have
a common lower bound on the powers of $z$.

For states of charges $\gamma,\delta$, put $m=m_0-(\mu,\gamma)$
and $n=n_0-(\mu,\delta)$ in \eqref{eq:bor}, with $m_0,n_0,j\in\Z$ fixed.
The charge
of each iterate is $\gamma+\delta$, and its mode index is
$m_0+n_0-i-(\mu,\gamma+\delta)$. The iterates vanish for large
$i$ in $U$. In the two products on the right of \eqref{eq:bor},
the mode acting first on the fixed vector vanishes for large
$i$ by the lower bounds just proved, uniformly in $t$.
Thus only finitely many terms occur, each polynomial in $t$.
For every integer $t$ the coset is $L$ itself, so the identity
holds in $U$. It therefore holds at $t=1/(2k)$. The indices
for charge $\gamma$ are $-(\mu,\gamma)+\Z$, as required.
The vacuum identity and the $L(-1)$-derivative property follow
in the same way.

The lowest weight in charge $\lambda+\mu$ is
$(\lambda+\mu,\lambda+\mu)/2$. Positive definiteness gives a
lower bound and finite weight multiplicities. As above,
Heisenberg modes isolate a pure exponential in any nonzero
submodule, and lattice fields then give every charge in the coset.

\Needspace{8\baselineskip}
\begin{proof}[Proof of Theorem~\ref{th:examples}]
We choose $Q$ independently of $k$. For the first example, let
$P$ be the additive submonoid of $L$ and $Q$ the corresponding
vertex subalgebra of $U$ given by
\[
  P=\{0\}\cup\{m\alpha+n\beta:m\ge1,\ n\in\Z\},\qquad
  Q=\bigoplus_{\gamma\in P}H e^\gamma.
\]
This $h$-stable vertex subalgebra contains $H$ and $\omega_U$.
Every nonzero charge in $P$ has positive $\alpha$-coefficient,
so each $\alpha+n\beta$ is indecomposable. Since mode products
add charges, a generating set must involve all these charges.
Every vector has only finitely many charge components. Thus $Q$
is not finitely generated, and neither is $V(Q)$ since
$V(Q)/S\cong Q$.

For the second example take $Q=H$. By \eqref{eq:preimage},
strong generating sets for $\C\vac_A+S$ and $\vac_D\otimes H$
together strongly generate $V(H)$. For the former subalgebra,
Lemma~\ref{lem:spanning} applied to the vacuum with truncation
bound zero gives a finite strong generating set.
In both examples $g^k=1$, and
$g$ acts on $R\otimes H e^\alpha\subseteq S$ by
$e^{-2\pi i/k}$. Thus $g$ has order exactly $k$.
Lemma~\ref{lem:preimage} gives the required module.

In the first example the nonzero charge spaces of $Q$ sum to
an ideal, since $P\cap(-P)=\{0\}$. Thus in both examples
$V(Q)$ surjects onto $H$, and so $V(Q)/C_2(V(Q))$ surjects onto
$H/C_2(H)$. This last quotient is a polynomial algebra in the
images of the two Heisenberg generators. Monomials with an
index below $-1$ lie in $C_2(H)$ by commutativity of creation
operators and translation. Conversely, for Heisenberg monomials
$x,y$, normal ordering gives at most $\wt x+\wt y$ creation
operators in each term of $x_{-2}y$. Its weight is
$\wt x+\wt y+1$, so at least one index is below $-1$.
The monomials with all indices $-1$ therefore give a basis
of $H/C_2(H)$. In particular both examples have infinite-dimensional
$C_2$-quotients.
\end{proof}

\Needspace{13\baselineskip}
\section*{Funding}
This research did not receive any specific grant from funding
agencies in the public, commercial, or not-for-profit sectors.

\section*{Declaration of competing interest}
The author declares that there are no known competing financial
interests or personal relationships that could have appeared to
influence the work reported in this paper.

\section*{Declaration of generative AI and AI-assisted technologies\texorpdfstring{\\}{ }%
in the manuscript preparation process}
During the preparation of this work, the author used ChatGPT
and Codex (OpenAI) to explore proof strategies, develop and
check mathematical arguments, and draft and edit the manuscript.
After using these tools, the author reviewed and revised the
manuscript and takes full responsibility for its content.
\renewcommand{\bibfont}{\small}

\smallskip
\noindent\small\emph{Note.} When an arXiv version is listed,
references to numbered results and pages refer to that version.
\end{document}